\documentclass[12pt,a4paper]{amsart}

\usepackage[margin=1.2in]{geometry}
\usepackage{amsmath,amssymb,amsfonts}
\usepackage{amsthm}
\usepackage{mathrsfs}
\usepackage{graphicx}
\usepackage{xcolor}

\usepackage{graphicx}%
\usepackage{amsmath,amssymb,amsfonts}%
\usepackage{amsthm}%
\usepackage{mathrsfs}%
\usepackage{xcolor}%
\usepackage{textcomp}%

\usepackage{tikz}
\usetikzlibrary{calc}
\usepackage{enumitem}
\usetikzlibrary{arrows.meta}

\usepackage{amscd,amsthm,amsfonts,latexsym,amssymb}

\usepackage{lmodern,amsmath,amssymb,booktabs,microtype}

\usetikzlibrary{patterns}
\usepackage{braket}

\usetikzlibrary{positioning,backgrounds,fit}

\definecolor{temporal}{RGB}{36,101,180}
\definecolor{spatial}{RGB}{184,52,52}

\tikzset{
    state/.style={
        draw,
        rounded corners=3pt,
        fill=white,
        minimum width=9mm,
        minimum height=8mm,
        inner sep=3pt
    },
    time/.style={
        temporal,
        thick,
        -{Stealth[length=2.4mm]}
    },
    space/.style={
        spatial,
        thick,
        -{Stealth[length=2.4mm]}
    },
    possible/.style={
        temporal,
        thick,
        dashed
    },
    future/.style={
        state,
        dashed,
        draw=gray,
        text=gray
    },
    figlabel/.style={
        font=\small,
        align=center
    }
}

\newtheorem{theorem}{Theorem} [section]
\newtheorem{lemma}[theorem]{Lemma}
\newtheorem{corollary}[theorem]{Corollary}
\newtheorem{proposition}[theorem]{Proposition}
\newtheorem{example}[theorem]{Example}

\newtheorem{definition}[theorem]{Definition}

\newcommand{\norm}[1]{||} 

\newcommand{\Ff}{{\mathcal F}}  
\newcommand{\Hh}{{\mathcal H}}  

\newcommand{\Ss}{{\mathcal S}}  
\newcommand{\Aa}{{\mathcal A}}  
\newcommand{\Bb}{{\mathcal B}}

\renewcommand{\phi}{\varphi}

\newcommand{\Om}{\Omega}

\newcommand{\red}[1]{\textcolor{red}{#1}}

\begin{document}

\title{Refinement Dynamics on Lattices of Finite $\sigma$-Algebras}

\author{Paul Baird}
\address{Laboratoire de Math\'ematiques de Bretagne Atlantique (LMBA), UMR 6205, CNRS, Universit\'e de Bretagne Occidentale, 6 avenue Victor Le Gorgeu, 29238 BREST, FRANCE}
\email{paul.baird@univ-brest.fr} 

\begin{abstract}
We study refinement graphs associated with the lattice of $\sigma$-algebras on a finite set. A notion of compatibility, defined through the commutativity of the associated equivalence relations, leads to a second graph encoding incompatibilities. We define spatial states in terms of accessible refinement subgraphs and temporal states in terms of acyclic orientations of their incompatibility graphs. A process of propagation, defined through joins over incoming neighbourhoods, gives rise to a growth model involving both spatial and temporal choices. Temporal states generate new spatial refinements, which in turn give rise to new temporal possibilities. Under propagation, total informational content is conserved, while a naturally associated combinatorial entropy is non-decreasing. We investigate the stabilisation of configurations and the existence and uniqueness of common extensions of probability measures, establishing a characterisation of compatibility in terms of measure extension. The dynamics is illustrated by a worked example on a five-element set. 
\end{abstract}

\maketitle

\section{Introduction}\label{sec1}

The $\sigma$-algebras on a finite set, ordered by inclusion,
form a lattice naturally identified with the lattice of
partitions of the set, ordered by refinement. Such systems
arise whenever one considers progressively finer resolutions
of a state space.

We define spatial states as subgraphs of the complete
refinement graph with the property that every vertex can
be reached from the trivial $\sigma$-algebra by a path of
atomic refinements. Temporal states are defined as acyclic
orientations of the associated graph connecting incompatible
partitions. A central aim of the paper is to establish a
mechanism by which temporal states induce spatial extension,
which in turn generates new temporal possibilities. This
interplay provides a growth model for the refinement graph
under which total informational content is conserved and
a naturally associated combinatorial entropy is non-decreasing.

The underlying motivation is to investigate to what extent structures reminiscent of space and time can be obtained from the elementary notion of distinction. Rather than assuming a space in which events occur, or a time with respect to which distinctions are introduced, we consider the mutual development of two combinatorial structures associated with refinement.

The refinement order on $\sigma$-algebras provides a natural notion of progressively finer distinctions, while acyclic orientations of the incompatibility graph induce partial orders reminiscent of causal structures. The essential feature of the model is that neither structure develops independently of the other.

Logical and combinatorial approaches to physical structure
have a long history. The lattice-theoretic formulation of
quantum propositions was introduced by Birkhoff and von
Neumann \cite{BvN}. Discrete causal structures have been
investigated in causal-set models of spacetime \cite{BLS},
while the consistent-histories approach studies consistent
families of quantum histories \cite{Gr}. The framework developed here differs from these approaches in that it takes the interplay between refinement and incompatibility as the basis of a growth model.

Within this framework, we also investigate the extent to
which probability measures defined on different vertices
of a refinement graph admit common extensions. In particular,
compatibility of partitions admits a characterisation in
terms of the existence of such extensions.

The paper is organised as follows.
Section~\ref{sec2} introduces the refinement lattice of finite
$\sigma$-algebras and the associated notions of commutativity
and compatibility.
Section~\ref{sec3} introduces the notions of spatial and
temporal state, while Section~\ref{sec4} studies their
propagation through incoming neighbourhoods and the choices
inherent in this process.
Section~\ref{sec5} establishes conservation and entropy
monotonicity properties and examines terminal configurations.
Section~\ref{sec6} discusses measure and consistency, notably
existence, uniqueness and obstructions to common extensions.
Section~\ref{sec7} presents an example of growth based on a
five-element universe. In Section~\ref{sec8} we conclude
with a discussion of possible connections with quantum theory
and the prospects for a quantum extension of the model, as well as how geometry might emerge.

An earlier investigation \cite{Baird2026} considered systems of refining $\sigma$-algebras primarily from
the viewpoint of endogenous probability measures. The present paper adopts a substantially different approach, developing a combinatorial growth model based on the interplay between spatial and temporal states. Measure-theoretic considerations enter subsequently, rather than forming the basis of the construction.

\section{Refinement and commutativity}\label{sec2}

We consider a finite set $\Omega$ together with the trivial $\sigma$-algebra
$$
\mathcal F_0 = \{\emptyset,\Omega\}.
$$
This represents a situation in which no distinctions are available: all elements of $\Omega$ are informationally indistinguishable.

More generally, informational structure will be represented by $\sigma$-algebras on $\Omega$. Passing from one $\sigma$-algebra to a finer one corresponds to the introduction of new distinctions.

\subsection{Distinctions as $\sigma$-algebras}

A $\sigma$-algebra $\mathcal F$ on $\Omega$ is a family
of subsets of $\Omega$ containing $\Omega$ and closed
under complements and countable unions. An \emph{atom}
of $\mathcal F$ is a nonempty set $A\in\mathcal F$ such
that no proper nonempty subset of $A$ lies in $\mathcal F$.
Since $\Omega$ is finite, the atoms of $\mathcal F$ form
a partition of $\Omega$, and $\mathcal F$ is uniquely
determined by this partition. Thus the refinement order
on $\sigma$-algebras corresponds exactly to the refinement
order on partitions of $\Omega$. Throughout the paper
we freely move between these equivalent viewpoints.

\subsection{Events as refinements}

An \emph{event} is modelled as a refinement
\[
\Ff \longrightarrow \Ff'
\]
where $\Ff'$ is a strict refinement of $\Ff$, i.e.
\[
\Ff \subsetneq \Ff'.
\]
Intuitively,
\begin{itemize}[leftmargin=2em]
\item An event ``carves'' one or more of the existing
atoms into smaller pieces.
\item A chain of refinements
\[
\Ff_0 \subsetneq \Ff_1 \subsetneq \cdots \subsetneq \Ff_n
\]
represents an \emph{increase in distinguishability}
in the universe.
\item Such chains express an ordering of informational
structures, not a temporal ordering of events. No notion
of time is implicit in the refinement order. The
relationship between refinement operations and temporal
ordering will be discussed in the context of compatibility
and incompatibility.
\end{itemize}

\subsection{Commutativity and compatibility}

The $\sigma$-algebras on a finite set $\Omega$, ordered by
inclusion, form a lattice. The \emph{join} of two
$\sigma$-algebras $\Aa$ and $\Bb$, denoted by $\Aa\vee\Bb$,
is their coarsest common refinement, whose atoms are the
non-empty intersections of atoms of $\Aa$ and $\Bb$.
The \emph{meet}, denoted by $\Aa\wedge\Bb$, is their
finest common coarsening, obtained by merging overlapping
atoms of $\Aa$ and $\Bb$, repeatedly if necessary.

Every $\sigma$-algebra $\Aa$ on $\Omega$ determines an
equivalence relation $R_{\Aa}$ on $\Omega$ by declaring
two elements equivalent when they lie in the same atom.
Note that the correspondence between $\sigma$-algebras
and their associated equivalence relations is
order-reversing:
\[
\Aa\subseteq\Bb
\quad\Longleftrightarrow\quad
R_{\Bb}\subseteq R_{\Aa}.
\]
Thus our ordering convention for partitions is dual to
that obtained by ordering their associated equivalence
relations by inclusion. 

We have the identities:
\begin{eqnarray*}
\Aa \vee \Bb & = & \sigma (\Aa \cup \Bb ), \\
\Aa \wedge \Bb & = & \Aa \cap \Bb \,.
\end{eqnarray*}

Given two relations $R$ and $S$ on a set $\Omega$,
we define their composition $R\circ S$ by
$(x,z)\in R\circ S$ if and only if there exists
$y\in\Omega$ such that $(x,y)\in S$ and $(y,z)\in R$.

\begin{definition}[Commuting refinements]\label{CR}
Let $\Aa$ and $\Bb$ be $\sigma$-algebras on the same
finite set $\Omega$, and let $R_{\Aa}$ and $R_{\Bb}$
denote their associated equivalence relations.
We say that $\Aa$ and $\Bb$ \emph{commute}, or are
\emph{compatible}, if
\[
R_{\Aa}\circ R_{\Bb}=R_{\Bb}\circ R_{\Aa}.
\]
In this case the corresponding partitions are called
\emph{commuting}.
\end{definition}
\noindent For any two $\sigma$-algebras $\Aa$ and $\Bb$,
we have
$$
R_{\Aa\vee\Bb}=R_{\Aa}\cap R_{\Bb}.
$$
Moreover, when $\Aa$ and $\Bb$ commute,
$$
R_{\Aa\wedge\Bb}
=R_{\Aa}\circ R_{\Bb}
=R_{\Bb}\circ R_{\Aa}.
$$
Indeed, the composition of two commuting equivalence
relations is itself an equivalence relation, and is
the smallest equivalence relation containing both.

Conversely, if $R_{\Aa}\circ R_{\Bb}$ is an
equivalence relation, then $\Aa$ and $\Bb$ commute.

In what follows, we will use the term \emph{commuting refinements} for pairs of $\sigma$-algebras whose associated equivalence relations commute. In physical language we may also call such refinements \emph{compatible}, as they represent distinctions that can coexist within a single informational state.

For economy of notation, we write partitions by separating
their atoms with vertical bars, so that, for example,
$12\mid34$ denotes the partition $\{\{1,2\},\{3,4\}\}$.
We use capital Roman letters for partitions and the
corresponding calligraphic letters for their associated
$\sigma$-algebras.

\begin{example}\label{ex:NC} 
Consider the three partitions of $\Omega=\{1,2,3,4\}$
given by
\[
A=12\mid34,\qquad B=13\mid24,\qquad B'=134\mid2.
\]
Let $\Aa$, $\Bb$ and $\Bb'$ denote the corresponding
$\sigma$-algebras. Then one can easily check that
$\Aa$ and $\Bb$ commute. On the other hand $2\sim_{\Aa} 1$ and $1 \sim_{\Bb'} 3$, hence $2$ is related to $3$ in $\sim_{\Bb'} \circ \sim_{\Aa}$. For $\sim_{\Aa} \circ \sim_{\Bb'}$ we need $y$ with $2\sim_{\Bb'} y$ and $y\sim_{\Aa} 3$. But $2\sim_{\Bb'} y$ forces $y =2$ but $2\sim_{\Aa} 3$ is false. So no such $y$ exists and $(2,3)$ is not in $\sim_{\Aa} \circ \sim_{\Bb'}$. So $\sim_{\Aa} \circ \sim_{\Bb'} \neq \sim_{\Bb'} \circ \sim_{\Aa}$, and $\Aa$ and $\Bb'$ are non-commuting refinements.
\end{example}

\noindent Commutativity expresses a structural
compatibility between two systems of distinctions:
the composition of their associated equivalence
relations is independent of the order of composition.
This property suggests analogies with:
\begin{itemize}[leftmargin=2em]
\item commuting observables in quantum mechanics,
\item space-like separated events in relativity.
\end{itemize}

Non-commutativity signals an order-dependence in
the composition of the equivalence relations,
suggesting a possible analogue of contextuality.
This order-dependence is purely structural and
does not in itself determine a temporal ordering.

There is a practical visual rule to check if partitions commute. Consider a five-element example with $\Om = \{ 1,2,3,4,5\}$. Take
$$
A = 123 \ \vert \ 45 , \qquad B = 12 \ \vert \ 345.
$$
form the table of interesections of their atoms: 
\begin{center}
\medskip
\begin{tabular}{l|ll}
\qquad & \qquad 12 &  \qquad 345   \\
\hline
& & \\
123 \quad & \qquad 12 & \qquad 3 \\
& & \\
45 & \qquad $\emptyset$ & \qquad 45 \\
\end{tabular}
\end{center} 
\medskip

\noindent The empty set, in conjunction with the three non-empty entries, immediately tells us that the partitions do not commute. Notice that 
$$
A \vee B = 12 \mid 3 \mid 45,
$$
has three atoms rather than four. As we shall confirm below, \emph{two distinct two-atom partitions commute if and only if their join has four atoms}. 

For arbitrary partitions, form the same table of intersections. If one can find a rectangular arrangement with three non-empty corners and one empty corner, then the partitions do not commute:
\medskip
\begin{center} 
\begin{tabular}{|cc}
\hline 
 & \\
$\qquad \neq \emptyset$ \qquad & \qquad $\neq \emptyset$ \\
&  \\
$\qquad \red{\emptyset}$ \qquad & \qquad $\neq \emptyset$ \\
\end{tabular}
\end{center} 
\medskip

\begin{lemma} 
Suppose $A$ and $B$ have respectively $p$ and $q$ atoms, and suppose their meet is the trivial partition:
$$
A \wedge B = P_0.
$$
Then 
$$
A  \text{ and} \  B \ \text{commute} \ \Longleftrightarrow \ |A\vee B| = pq,
$$
where the vertical bars denote the number of atoms.
\end{lemma} 
More generally we have the following criterion.
\begin{lemma} 
Let $M_1, \ldots , M_k$ be the atoms of $A\wedge B$, and let $p_i$ and $q_i$, denote the respective numbers of atoms of $A$ and $B$ contained in $M_i$. Then 
$$
A  \text{ and} \  B \ \text{commute} \ \Longleftrightarrow \ |A\vee B| = \sum_{i = 1}^kp_iq_i. 
$$
In other words, within each atom of the meet, every atom of $A$ must interesect every atom of $B$.
\end{lemma} 

\begin{corollary} Suppose $A$ has $p$ atoms and $B$ has $q$ atoms, with trivial meet, and 
$$
pq > |\Omega |.
$$
Then they caonnot commute, since their join cannot have more atoms that there are elements in the universe.
\end{corollary}
For example, in a five element universe, two three-atom partitions with trivial meet are necessarily incompatible since $3\times 3 = 9 > 5$.

\section{Spatial and temporal states}\label{sec3}
\begin{figure}[htbp] 
\centering

\begin{tikzpicture}[
    state/.style={
        draw,
        rounded corners=3pt,
        minimum width=2.3cm,
        minimum height=1.1cm,
        align=center,
        fill=white
    },
    refinement/.style={
        red!80!black,
        thick,
        -{Stealth}
    },
    incompatible/.style={
        blue!80!black,
        thick
    }
]


\node[state] (P0) at (0,0)
    {$P_0$\\$1234$};

\node[state] (A) at (3.4,2.5)
    {$A$\\$12\mid34$};

\node[state] (B) at (3.4,0)
    {$B$\\$124\mid3$};

\node[state] (C) at (3.4,-2.5)
    {$C$\\$13\mid24$};

\node[state] (D) at (6.8,1.3)
    {$D$\\$12\mid3\mid4$};

\node[state] (E) at (6.8,-2.5)
    {$E$\\$13\mid2\mid4$};

\node[state] (Pstar) at (10.2,0)
    {$P_\ast$\\$1\mid2\mid3\mid4$};


\draw[refinement] (P0) -- (A);
\draw[refinement] (P0) -- (B);
\draw[refinement] (P0) -- (C);

\draw[refinement] (A) -- (D);
\draw[refinement] (B) -- (D);
\draw[refinement] (C) -- (E);

\draw[refinement] (D) -- (Pstar);
\draw[refinement] (E) -- (Pstar);


\draw[incompatible] (A) -- (B);
\draw[incompatible] (B) -- (C);
\draw[incompatible] (D) -- (E);

\draw[incompatible] (A) -- (E);
\draw[incompatible] (B) -- (E);
\draw[incompatible] (C) -- (D);

\end{tikzpicture}

\caption{Selected partitions of $\Omega=\{1,2,3,4\}$.
Red arrows represent atomic refinements;
blue edges connect non-commuting partitions.}
\label{fig:refinementgraph}

\end{figure}
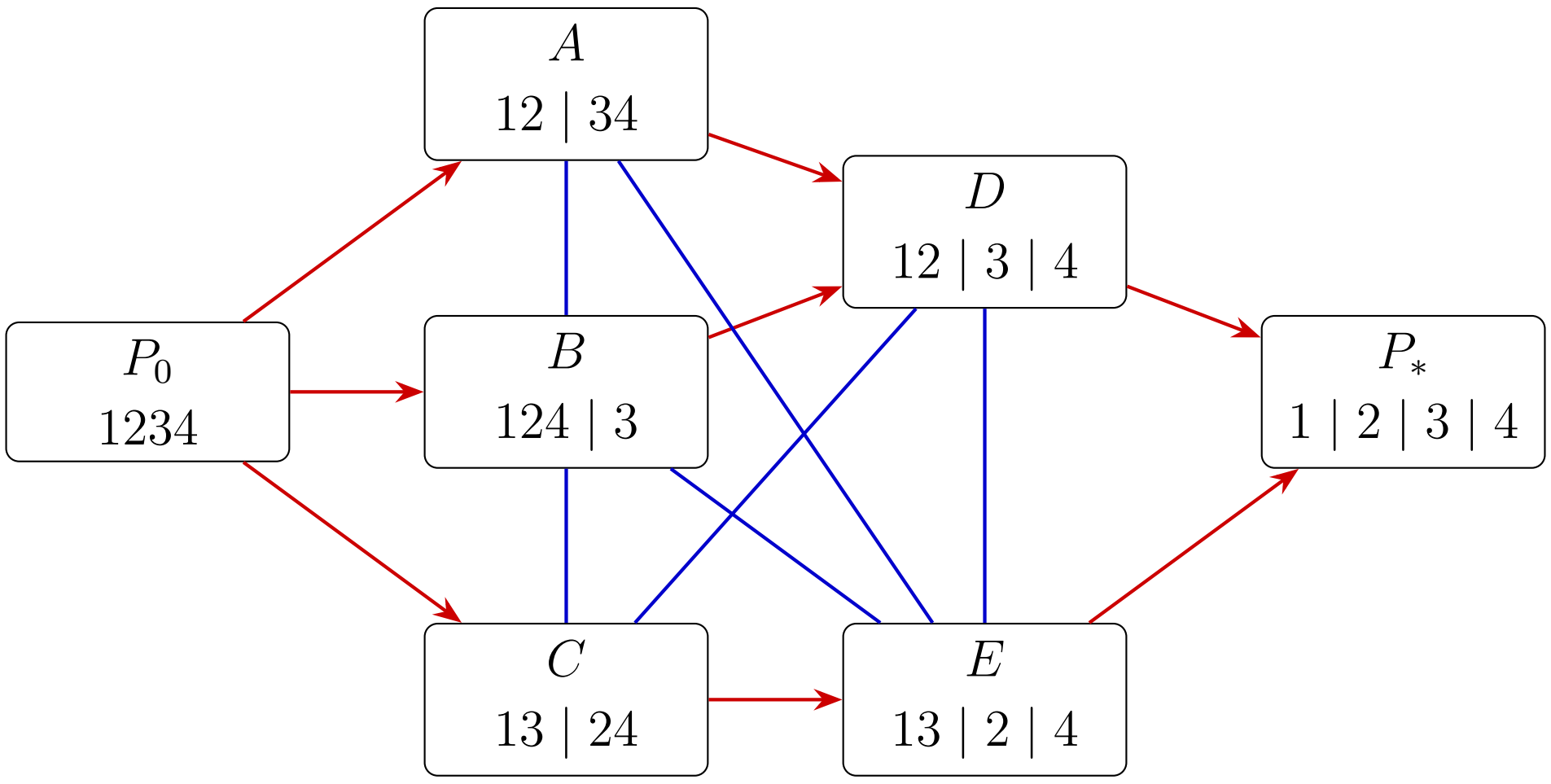

We now develop the combinatorial structure generated by successive
refinements of $\sigma$-algebras on the finite set $\Omega$.
A refinement sequence
\[
\mathcal F_0 \subseteq \mathcal F_1 \subseteq \mathcal F_2 \subseteq \cdots
\]
forms a directed system in the poset of $\sigma$-algebras ordered by
refinement.
\begin{definition} (Atomic refinement).
A refinement $ \mathcal{F} \to \mathcal{G} $ is \emph{atomic} if exactly one atom of $\mathcal{F}$ is subdivided, and all others remain unchanged.
\end{definition} 
Atomic refinements therefore generate the directed system of
$\sigma$-algebras under consideration. 
\begin{proposition} 
Every finite refinement can be expressed (non-uniquely) as a finite sequence of atomic refinements.
\end{proposition} 
\begin{proof}
Every refinement of finite partitions can be obtained by
successively subdividing atoms.
Equivalently, if $P(\mathcal F)$ and $P(\mathcal G)$ are the atom
partitions with $P(\mathcal G)$ refining $P(\mathcal F)$,
one may split the atoms of $P(\mathcal F)$ one at a time until
$P(\mathcal G)$ is obtained.
\end{proof}
Each atomic refinement corresponds to the creation of a new distinction. These elementary refinements generate a dependency structure
that will be represented by a directed graph whose red edges represent atomic refinements. We connect non-cummuting partitions with blue edges, as in the example on a 4-element universe given by Figure \ref{fig:refinementgraph}.

For the complete refinement graph, the number of ways of partitioning a set of $n$ elements is given by the Bell number $B_n$. The number of partitions of $n$ elements into exactly $k$ atoms is the Stirling number of the second kind $S(n,k)$, so in general:
$$
B_n = \sum_{k = 1}^n S(n,k).
$$
In the example of the 4-element universe:
$$
B_4 = 1 + 7 + 6 + 1 = 15.
$$
The Bell number $B_n$ grows rapidly with $n$. The first few are given by:
$$
B_0 = B_1 = 1, \quad B_2 = 2, \quad B_3 = 5, \quad B_4 = 15, \quad B_5 = 52, \quad B_6 = 203, \quad B_7 = 877, \quad B_8 = 4140\,.
$$
The complete refinement graph on a 4-element universe is given by the Hasse diagram of the partition on four elements: 

\bigskip

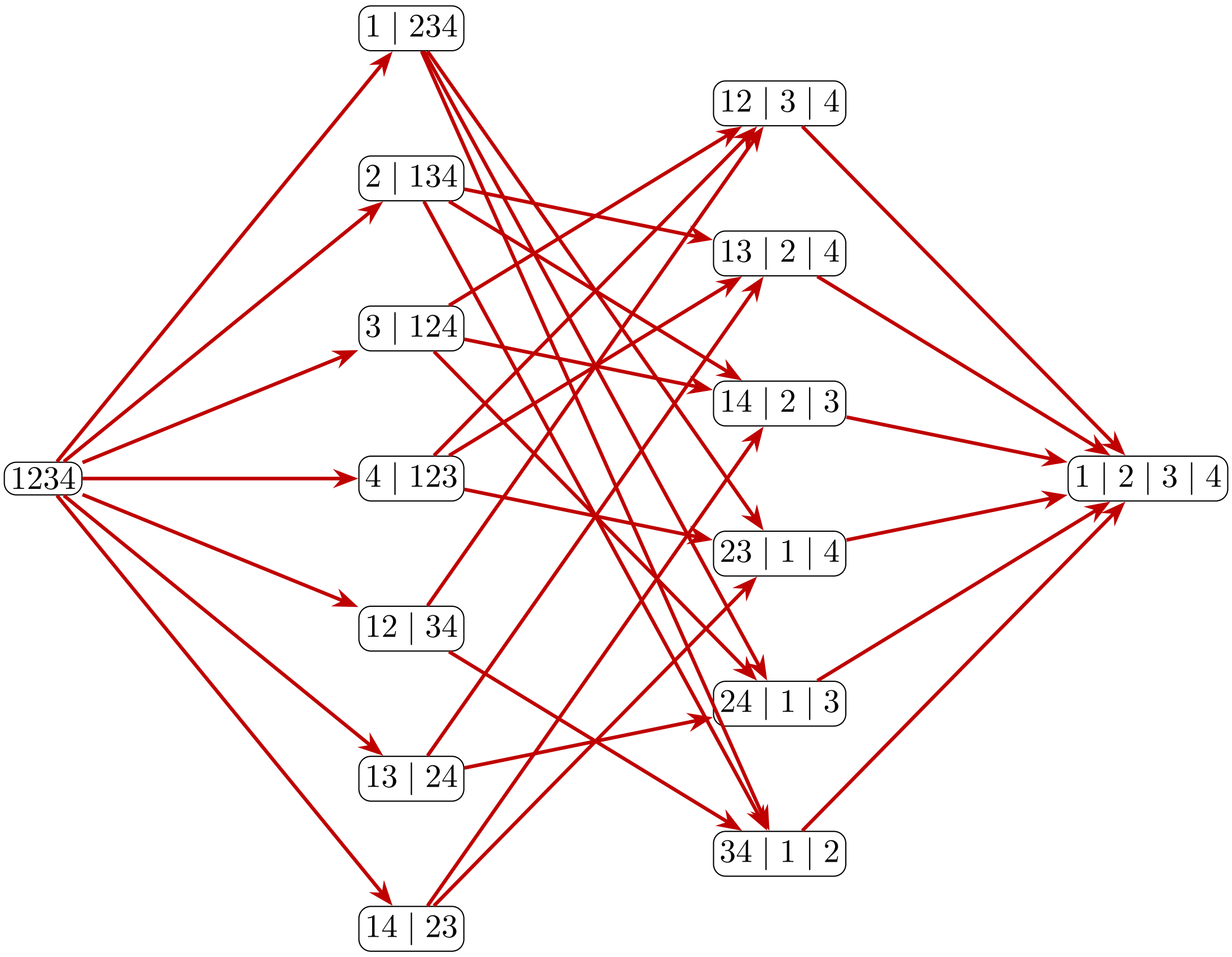
\begin{tikzpicture}[
scale=0.8,
    >=Stealth,
    x=1.8cm,
    y=1.1cm,
    part/.style={
        draw,
        rounded corners,
        rectangle,
        inner sep=2pt,
        font=\small,
        fill=white
    },
    rededge/.style={
        ->,
        very thick,
        red!75!black
    }
]


\node[part] (P0) at (0,0) {$1234$};

\node[part] (A1) at (3, 6) {$1\mid234$};
\node[part] (A2) at (3, 4) {$2\mid134$};
\node[part] (A3) at (3, 2) {$3\mid124$};
\node[part] (A4) at (3, 0) {$4\mid123$};
\node[part] (A5) at (3,-2) {$12\mid34$};
\node[part] (A6) at (3,-4) {$13\mid24$};
\node[part] (A7) at (3,-6) {$14\mid23$};

\node[part] (B1) at (6, 5) {$12\mid3\mid4$};
\node[part] (B2) at (6, 3) {$13\mid2\mid4$};
\node[part] (B3) at (6, 1) {$14\mid2\mid3$};
\node[part] (B4) at (6,-1) {$23\mid1\mid4$};
\node[part] (B5) at (6,-3) {$24\mid1\mid3$};
\node[part] (B6) at (6,-5) {$34\mid1\mid2$};

\node[part] (Pstar) at (9,0) {$1\mid2\mid3\mid4$};


\draw[rededge] (P0) -- (A1);
\draw[rededge] (P0) -- (A2);
\draw[rededge] (P0) -- (A3);
\draw[rededge] (P0) -- (A4);
\draw[rededge] (P0) -- (A5);
\draw[rededge] (P0) -- (A6);
\draw[rededge] (P0) -- (A7);

\draw[rededge] (A1) -- (B4);
\draw[rededge] (A1) -- (B5);
\draw[rededge] (A1) -- (B6);

\draw[rededge] (A2) -- (B2);
\draw[rededge] (A2) -- (B3);
\draw[rededge] (A2) -- (B6);

\draw[rededge] (A3) -- (B1);
\draw[rededge] (A3) -- (B3);
\draw[rededge] (A3) -- (B5);

\draw[rededge] (A4) -- (B1);
\draw[rededge] (A4) -- (B2);
\draw[rededge] (A4) -- (B4);

\draw[rededge] (A5) -- (B1);
\draw[rededge] (A5) -- (B6);

\draw[rededge] (A6) -- (B2);
\draw[rededge] (A6) -- (B5);

\draw[rededge] (A7) -- (B3);
\draw[rededge] (A7) -- (B4);

\draw[rededge] (B1) -- (Pstar);
\draw[rededge] (B2) -- (Pstar);
\draw[rededge] (B3) -- (Pstar);
\draw[rededge] (B4) -- (Pstar);
\draw[rededge] (B5) -- (Pstar);
\draw[rededge] (B6) -- (Pstar);

\end{tikzpicture}

\bigskip

The complete refinement graph represents the totality
of possible refinements of a finite universe $\Omega$.
We denote this graph by $\Gamma_R$, with initial
vertex $\mathcal F_0$.

\begin{definition}(Spatial state).
A spatial state is a subgraph $\Ss$ of $\Gamma_R$
containing the initial vertex $\mathcal F_0$, in which
every vertex is accessible from $\mathcal F_0$ by a
directed path lying entirely within $\Ss$.
\end{definition}

Since the refinement graph is finite and acyclic,
the accessibility condition admits an equivalent
local formulation:
\begin{center}
\mbox{\textit{Every vertex of $\Ss$ other than $\mathcal F_0$
has strictly positive red in-degree in $\Ss$.}}
\end{center}
Our definition gives us a natural notion of an elementary extension of a spatial state.
Given a spatial state $S$, introduce a vertex $\mathcal F'$ not already belonging to $S$, together with a red edge
\[
\mathcal F\xrightarrow{\mathrm{red}}\mathcal F',
\qquad \mathcal F\in S.
\]
The resulting graph $S'$ is automatically a spatial state.

Thus the set of available elementary spatial extensions is determined by the boundary of the existing spatial state within the complete refinement graph.
But which of those extensions are selected? This is precisely where we would like the temporal configuration to intervene.

Blue edges may admit several orientations, subject to acyclicity as a global constraint. 
\begin{definition}[Temporal state]
A temporal state of a refinement graph is an
acyclic orientation of its incompatibility edges.
\end{definition}

In Figure \ref{fig:refinementgraph} there are three undirected cycles: 
\medskip

$A  \relbar  B  \relbar  E  \relbar  A$ 

$B  \relbar  C  \relbar  D  \relbar  E  \relbar B$

$A  \relbar  B  \relbar  C  \relbar  D  \relbar  E  \relbar  A$

\medskip

\noindent None of these must become a directed cycle if the temporal states are to impose a consistent causal structure. There are six blue edges, giving $2^6 = 64$ possible orientations before imposing any constraints. If we fix the orientation of $BE$, there are three acyclic orientations of the triangle $ABE$, and seven acyslic orinetations of the quadrilateral $BCDE$. Consquently, the number of acyclic orientations of the entire blue graph is 
$$
2 \times 3 \times 7 = 42\,.
$$
The complete temporal graph on four elements is sketched below. 

\bigskip

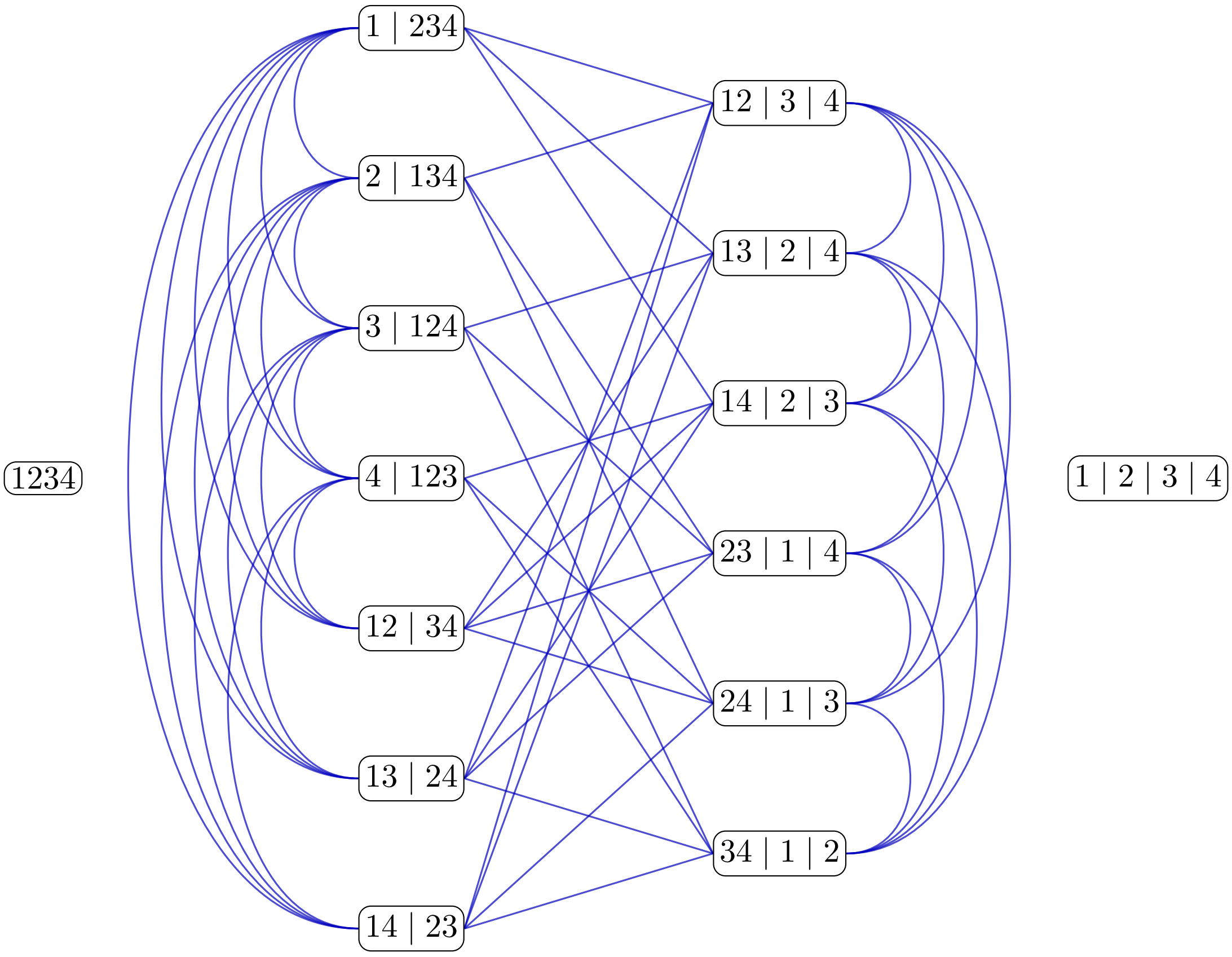
\pgfdeclarelayer{background}
\pgfsetlayers{background,main}

\usetikzlibrary{backgrounds}

\begin{tikzpicture}[
scale=0.8,
    x=1.8cm,
    y=1.1cm,
    part/.style={
        draw,
        rounded corners,
        rectangle,
        inner sep=2pt,
        font=\small,
        fill=white
    },
    blueedge/.style={
        blue!75!black,
        line width=0.6pt,
        opacity=0.7
    }
]


\node[part] (P0) at (0,0) {$1234$};


\node[part] (A1) at (3, 6) {$1\mid234$};
\node[part] (A2) at (3, 4) {$2\mid134$};
\node[part] (A3) at (3, 2) {$3\mid124$};
\node[part] (A4) at (3, 0) {$4\mid123$};
\node[part] (A5) at (3,-2) {$12\mid34$};
\node[part] (A6) at (3,-4) {$13\mid24$};
\node[part] (A7) at (3,-6) {$14\mid23$};


\node[part] (B1) at (6, 5) {$12\mid3\mid4$};
\node[part] (B2) at (6, 3) {$13\mid2\mid4$};
\node[part] (B3) at (6, 1) {$14\mid2\mid3$};
\node[part] (B4) at (6,-1) {$23\mid1\mid4$};
\node[part] (B5) at (6,-3) {$24\mid1\mid3$};
\node[part] (B6) at (6,-5) {$34\mid1\mid2$};


\node[part] (Pstar) at (9,0) {$1\mid2\mid3\mid4$};

\begin{scope}[on background layer]


\foreach \i/\j in {
    1/2,1/3,1/4,1/5,1/6,1/7,
    2/3,2/4,2/5,2/6,2/7,
    3/4,3/5,3/6,3/7,
    4/5,4/6,4/7%
}{
    \pgfmathsetmacro{\bow}{0.6+0.65*(\j-\i)}
    \draw[blueedge] (A\i.west)
        .. controls +(-\bow cm,0)
        and +(-\bow cm,0) ..
        (A\j.west);
}


\foreach \i/\j in {
    1/2,1/3,1/4,1/5,
    2/3,2/4,2/6,
    3/5,3/6,
    4/5,4/6,
    5/6%
}{
    \pgfmathsetmacro{\bow}{0.6+0.65*(\j-\i)}
    \draw[blueedge] (B\i.east)
        .. controls +(\bow cm,0)
        and +(\bow cm,0) ..
        (B\j.east);
}


\foreach \i/\j in {
    1/1,1/2,1/3,
    2/1,2/4,2/5,
    3/2,3/4,3/6,
    4/3,4/5,4/6,
    5/2,5/3,5/4,5/5,
    6/1,6/3,6/4,6/6,
    7/1,7/2,7/5,7/6%
}{
    \draw[blueedge] (A\i.east) -- (B\j.west);
}

\end{scope}
\end{tikzpicture}

\bigskip

Represent a configuration of the universe by a pair
\[
\mathcal U=(\mathcal S,\tau),
\]
where $\mathcal S$ is a collection of realised spatial states and $\tau$ is an acyclic orientation of the incompatibility graph induced by $\mathcal S$.

We also allow partial orientations, in which certain temporal relationships remain unresolved.

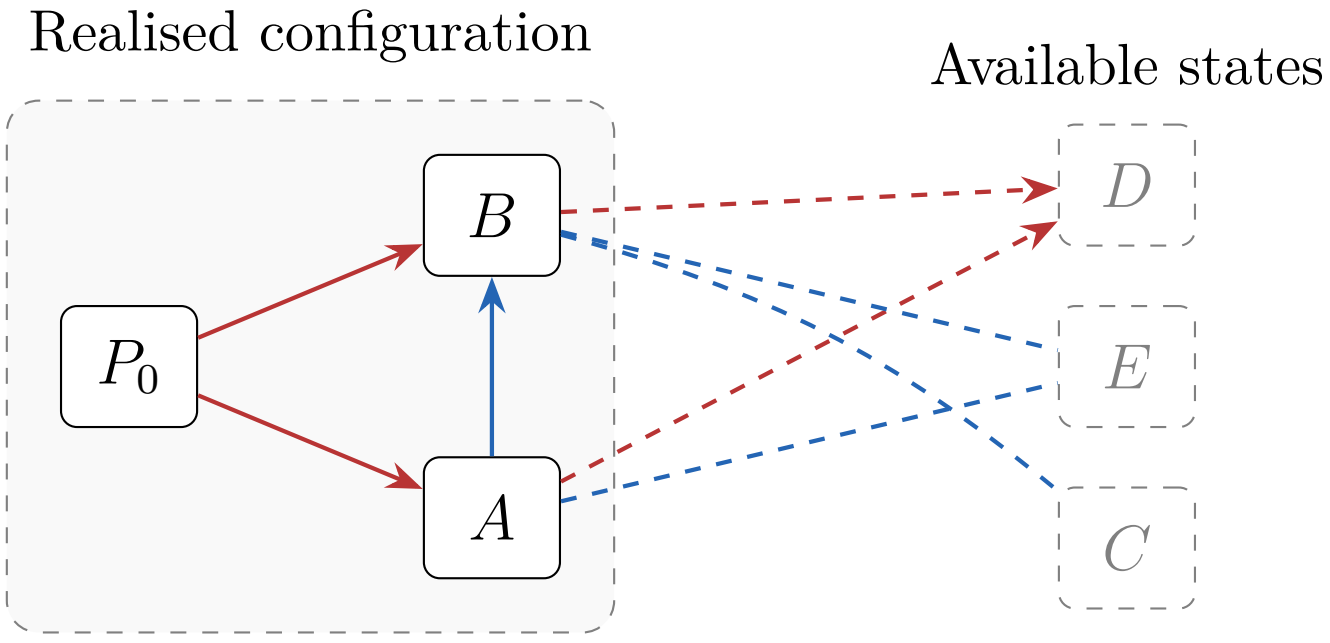
\begin{center}
\begin{tikzpicture}[x=1.2cm,y=1cm]
\node[state] (p) at (0,0) {$P_0$};
\node[state] (a) at (2,-1) {$A$};
\node[state] (b) at (2,1) {$B$};
\node[future] (d) at (5.5,1.2) {$D$};
\node[future] (e) at (5.5,0) {$E$};
\node[future] (c) at (5.5,-1.2) {$C$};
\begin{scope}[on background layer]
\node[draw=gray,dashed,rounded corners=6pt,fit=(p)(a)(b),inner sep=10pt,fill=gray!5] (r) {};
\end{scope}
\node[figlabel,above=3pt of r] {Realised configuration};
\node[figlabel] at (5.5,2) {Available states};
\draw[space] (p)--(a);\draw[space] (p)--(b);\draw[time] (a)--(b);
\draw[space,dashed] (a)--(d);\draw[space,dashed] (b)--(d);
\draw[possible] (a)--(e);\draw[possible] (b)--(e);\draw[possible] (b) to[bend left=12] (c);
\end{tikzpicture}

{\small\itshape A schematic representation of a partially realised universe within a larger structure of possibilities (selected edges only).}
\end{center}
The problem is to investigate extensions
\[
(\mathcal S,\tau)\longrightarrow(\mathcal S',\tau').
\]
Such an extension will involve new spatial states, new temporal orientations, or both.
\emph{Choice} finds its natural mathematical expression, since there may be several admissible extensions of a given configuration.

The physical motivation can be summed up as follows: 

\begin{center}
\mbox{\textit{Time brings about distinctions ---
space and distinctions bring about time.}}
\end{center}

\section{Refinement dynamics} \label{sec4} 

\subsection{Incoming arrows generate refinements}
Let us take three spatial states from our four-element universe:
\[
\begin{aligned}
 A&=12\mid34,\\
 B&=124\mid3,\\
 C&=13\mid24.
\end{aligned}
\]
Recall that $A$ and $C$ commute, but neither commutes with $B$.

Suppose we realise the following temporal state:
\[
 A\longrightarrow B\longleftarrow C.
\]
One interprets the incoming arrows at $B$ as exerting pressure on $B$ to incorporate the distinctions represented by $A$ and $C$.

The natural mathematical operation is given by
\[
 B'=B\vee A\vee C,
\]
so that in this example,
\[
 B'=1\mid2\mid3\mid4.
\]
Suppose now we reverse the temporal orientation:
\[
 A\longleftarrow B\longrightarrow C.
\]
Applying the same rule, we now obtain two separate refinements:
\[
\begin{aligned}
 A'&=A\vee B=12\mid3\mid4,\\
 C'&=C\vee B=24\mid1\mid3.
\end{aligned}
\]
The contrast is striking.

\begin{center}
\begin{tikzpicture}
\begin{scope}
\node[figlabel,font=\small\bfseries] at (0,3.8) {Converging temporal arrows};
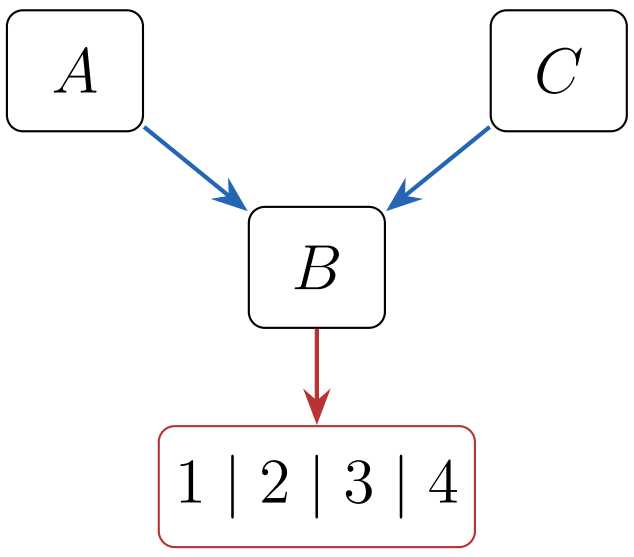
\node[state] (a) at (-1.6,3) {$A$};
\node[state] (c) at (1.6,3) {$C$};
\node[state] (b) at (0,1.7) {$B$};
\node[state,draw=spatial] (j) at (0,.25) {$1\mid2\mid3\mid4$};
\draw[time] (a)--(b);\draw[time] (c)--(b);\draw[space] (b)--(j);
\node[figlabel] at (0,-.55) {One joint refinement is generated.};
\end{scope}
\begin{scope}[xshift=8cm]
\node[figlabel,font=\small\bfseries] at (0,3.8) {Diverging temporal arrows};
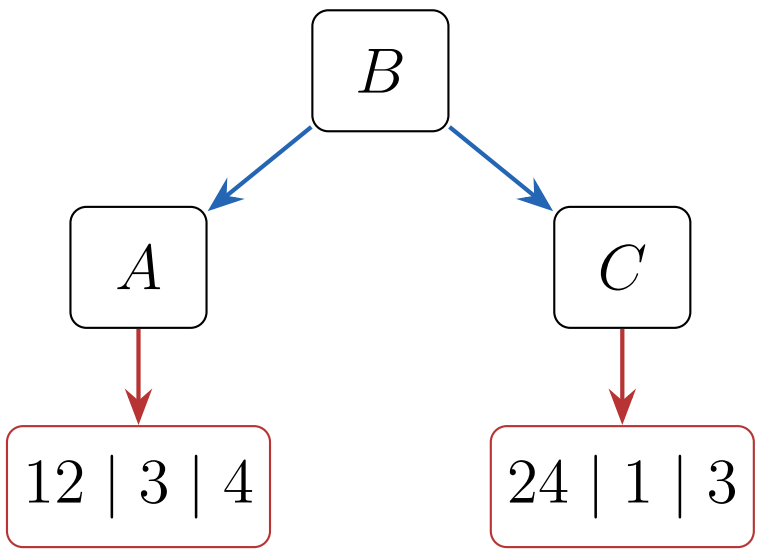
\node[state] (b) at (0,3) {$B$};
\node[state] (a) at (-1.6,1.7) {$A$};
\node[state] (c) at (1.6,1.7) {$C$};
\node[state,draw=spatial] (j1) at (-1.6,.25) {$12\mid3\mid4$};
\node[state,draw=spatial] (j2) at (1.6,.25) {$24\mid1\mid3$};
\draw[time] (b)--(a);\draw[time] (b)--(c);\draw[space] (a)--(j1);\draw[space] (c)--(j2);
\node[figlabel] at (0,-.55) {Two distinct refinements are generated.};
\end{scope}
\end{tikzpicture}
\end{center}
The original spatial states are identical in both configurations. Only the temporal orientation differs. Yet the resulting spatial refinements are different.

\medskip

\emph{We thus have a candidate mechanism whereby temporal structure generates spatial structure.}

\subsection{A general formulation}
Given a configuration $(\mathcal S,\tau)$ and a vertex
$A\in V(\mathcal S)$, we define the \emph{incoming
neighbourhood} of $A$ by
\[
N^-_\tau(A)=
\{B\in V(\mathcal S):B\xrightarrow{\tau}A\},
\]
where $V(\mathcal S)$ denotes the vertex set of
$\mathcal S$. For example, given the temporal state $A\longrightarrow B\longleftarrow C$ above, $N^-_\tau(\mathcal F) = \{ A, C\}$ , whereas $N^-_\tau(A) = N^-_\tau(B) = \emptyset$. 

To each vertex $A\in V(\Ss)$ we associate the refinement
\[
\boxed{A^+=\bigvee_{B\in N^-_\tau(A)\cup\{A\}}B.}
\]
When there are no incoming blue arrows at $A$,
we simply have $A^+=A$.

Note, this rule:
\begin{itemize}
\item requires no numerical parameters.
\item requires no measure.
\item depends entirely on the existing combinatorial structure.
\item is invariant under relabelling the elements of $\Omega$.
\item always produces a refinement, and a strict one whenever there is an incoming incompatibility arrow.
\end{itemize}
Of course, the resulting partition might already belong to the realised configuration, in which case no new spatial state is introduced.

Also, the refinement need not be atomic. In our converging example, $B$ goes from two atoms to four. 

\subsection{The interplay}
We now have the beginnings of a reciprocal mechanism:
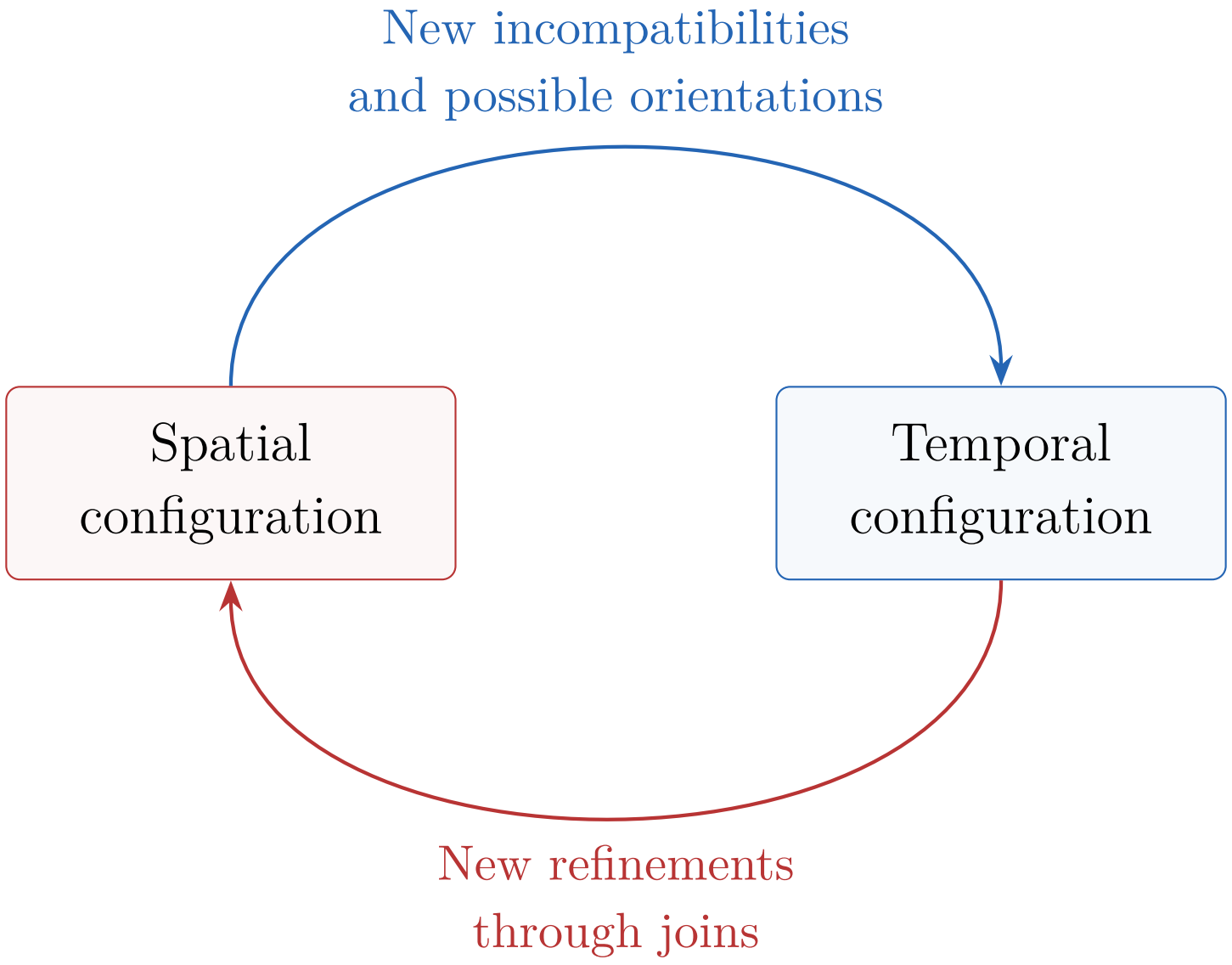
\begin{center}
\begin{tikzpicture}
\node[state,draw=spatial,fill=spatial!4,minimum width=3.5cm,minimum height=1.5cm,align=center] (s) at (-3,0) {Spatial\\configuration};
\node[state,draw=temporal,fill=temporal!4,minimum width=3.5cm,minimum height=1.5cm,align=center] (t) at (3,0) {Temporal\\configuration};
\draw[time] (s.north) to[out=90,in=90,looseness=1.05] node[above=2pt,figlabel]{New incompatibilities\\and possible orientations} (t.north);
\draw[space] (t.south) to[out=-90,in=-90,looseness=1.05] node[below=2pt,figlabel]{New refinements\\through joins} (s.south);
\end{tikzpicture}
\end{center}
The spatial configuration determines possible temporal relationships. The temporal configuration, through the proposed join rule, determines possible new spatial distinctions.
Those new distinctions may introduce further incompatibilities, and hence further temporal possibilities.

\subsection{Refinement propagation algorithm} 
We define an algorithm whereby an initial spatial state $\mathcal S$ propagates:
\begin{enumerate}
\item The initial spatial state $\mathcal S$ is given.
\item Construct the incompatibility graph: unoriented blue edges.
\item A temporal state $\tau$ is defined: choice of acyclic orientation of the blue edges.
\item Propagation by joins: an enlarged spatial state ${\mathcal S}'$ appears consisting of the existing spacial state together with newly generated refinements. 
\end{enumerate} 
Choice appears at two points in this algorithm: at step 3, with the choice of temporal state, and at step 4, with the choice of atomic refinement paths connecting $\mathcal S$ with the newly generate refinements. In order to attribut probabilities to these choices, we discuss information and entropy in the next section. 

A further question is as follows. When we enlarge the spatial state, do we allow ourselves to reorient the existing blue arrows, or must their orientations be preserved? If the past is recorded in the present, it would seem natural to require
$$
\tau '\vert_{E_B(\mathcal S)} = \tau\,,
$$
where $E_B(\mathcal S)$ denotes the set of incompatibility edges (blue edges) associated with $\mathcal S$. In other words, the choice at step 3 concerns the orientation of the \emph{new} blue edges, subject to consistency with the existing temporal structure. Note that there is no obstruction to the existence of such an acyclic extension. One can always orient the edges connecting old vertices to new vertices towards the the new vertices, and choose an acyclic orientation among the latter. This will be discussed further below. 

\section{Information and entropy} \label{sec5} 

\subsection{Information and entropy} 
Given a spatial state $\mathcal S$, define its \emph{total informational content} by
$$
J(\mathcal S ) := \bigvee_{\mathcal A \in V(\mathcal S)} A\,.
$$ 
Since every partition generated by our propagation rule is a join of partitions already belonging to $\mathcal S$, we have
$$
A^+ \subseteq J(\mathcal S),
$$
where we are identifying partitions with their associated $\sigma$-algebras. If $\mathcal S '$ is obtained by adjoining these refinements, together with any necessary intermediate atomic refinements lying below them, then
$$
\boxed{J(\mathcal S ') = J(\mathcal S)\,.}
$$
Thus the total informational content is an invariant of the propagation algorithm.

Let $a(\mathcal S) = \vert \mathcal T (\mathcal S)\vert$ denote the number of acyclic orientations of the blue graph associated with the spatial state $\mathcal S$. Define the \emph{entropy} to be the quantity
$$
\boxed{\mathcal H (\mathcal S) := \log a(\mathcal S)\,,}
$$
where we take the logarithm to base $2$. 
This has something of the character of Boltzmann's entropy: the logarithm of the number  of configurations available to the system. 

We have already observed that every acyclic orientation of the blue graph associated with $\mathcal S$ can be extended to an acyclic orientation of the blue graph associated with $\mathcal S '$. Consequently, the restriction map 
\begin{eqnarray*}
\mathcal T(\mathcal S ') & \rightarrow & \mathcal T (\mathcal S) \\
\tau ' & \mapsto & \tau '\vert_{E_B(\mathcal S)} 
\end{eqnarray*} 
is surjective. It follows immediately that 
$$
a(\mathcal S ') \geq a (\mathcal S),
$$
and therefore 
$$
\boxed{\mathcal H(\mathcal S ') \geq \mathcal H (\mathcal S)\,.}
$$
Moreover, the inequality is strict whenever the expansion introduces at least one new blue edge. Indeed, each old orientation then admits at least two distinct acyclic extensions. This, therefore, provides a candidate entropy that is non-decreasing under expansion, alongside a total informational content that is conserved. 

\subsection{Spatial and temporal choice} 
Consider once more our three partitions 
$$
A = 12 \mid 34 , \quad B = 124 \mid 3, \quad C = 13 \mid 24,
$$
with temporal configuration 
$$
A \longrightarrow B \longleftarrow C \,.
$$
Propagation gives
$$
B^+ = A \vee B \vee C = 1\mid 2 \mid 3 \mid 4\,.
$$
There are precisely three atomic refinement paths connecting $B$ to $B^+$ passing through $12 \mid 3 \mid 4$, $14 \mid 2 \mid 3$, and $24 \mid 1 \mid 3$\,. Note that these three intermediate partitions have different compatibility properties with respect to the existing spatial configuration. 
\bigskip

\begin{tabular}{lll} 
Intermediate partition & $\qquad$ Incompatible with $A$ &  $\qquad$ Incompatible with $C$ \\
 & & \\ 
$12 \ \vert \ 3 \ \vert \ 4$ & $\qquad$ No & $\qquad$ Yes \\
& & \\ 
 $14 \ \vert \ 2 \ \vert \ 3$ & $\qquad$ Yes & $\qquad$ Yes \\
 & & \\
 $24 \ \vert \ 1 \ \vert 3$ & $\qquad$ Yes & $\qquad$ No \\
 \end{tabular} 
 
  \bigskip
 \noindent Thus the middle route generates two new blue edges, whereas each of the other routes generates only one. So even with identical intitial spatial and temporal data, different choices of refinement path produce structurally different possibilities for further temporal development. There are now two distinct sources of uncertainty:
 \begin{itemize} 
 \item Temporal choice: which acyclic orientation is given to the incompatibility edges?
 \item Spatial choice: which atomic refinement paths connect a partition to its propagated refinement? 
 \end{itemize} 
 
 Recall, the entropy of a spatial state $\mathcal S$  is given by $\mathcal H (\mathcal S) = \log a(\mathcal S)$, where $a(\mathcal S)= \vert \mathcal T (S)\vert$ is the number of acyclic orientations of the blue graph associated with $\mathcal S$. In the above example, initially, the blue graph consists of two edges $AB$ and $BC$. All four orientations are acylic. If we select the first atomic refinement path, the blue graph becomes a tree with three edges. All eight orinetations are acyclic. Similarly for the third refinement path. If we select the middle path, the blue graph becomse a four-cycle. Of its sixteen possible orientations, two are cyclic. Thus we obtain:
 
 \medskip
 
 \begin{tabular}{lcc} 
 Spatial state &  Combinatorial entropy & \ \ No. of possible temporal states \\ 
 \hline 
 & & \\
 Initial spatial state & 1.386 & 4 \\
 & & \\ 
 First refinement route & 2.079 & 8 \\
 & & \\
 Middle refinement route & 2.638 & 14 \\
 & & \\
 Third refinement route & 2.079 & 8 \\
 \end{tabular} 
 
 \medskip
 
 \noindent Not that the total informational content in all four cases is identical:
 $$
 J(\mathcal S) = 1 \ \vert \ 2 \ \vert \ 3 \ \vert \ 4 \ \,,
 $$
 whereas the choice of spatial refinement path affects the increase in combinatorial entropy. 
 
 We have arrived at two mathematical results which have a resemblance to the first and second laws of thermodynamics. 
 
 \medskip

\begin{tabular}{ll}
Quantity & \ \ \ \ Behaviour under propagation \\
\hline 
&  \\
Total informational content $J(\mathcal S)$ & \ \ \ \ Conserved \\
& \\
Combinatorial entropy  $\mathcal H (\mathcal S)$ & \ \ \ \ Non-decreasing \\
\end{tabular} 

\medskip

Note, our entropy counts all possible temporal states supported by the spatial configuration, not just the orientations still available once earlier temporal decisions have been fixed. 

A natural starting point is to suppose equiprobable temporal states. Given a spatial state $\mathcal S$, we put 
$$
p(\tau \ \vert \ \mathcal S ) = \frac{1}{\vert \mathcal T(\mathcal S)\vert}.
$$ 
This gives our combinatorial entropy a precise interpretation: under equiprobability, it is exactly the Shannon entropy of the distribution on temporal states. 

We now address spatial choices, which we weight by entropy.  Suppose, for a given temporal configuration, there are $k$ possible atomic refinement routes giving rise to spatial states $\Ss_1, \Ss_2, \ldots , \Ss_k$. Then define
\begin{equation} \label{prob1}
p_i = \frac{\Hh (\Ss_i)}{\sum_{j=1}^k \Hh (\Ss_j)}\,,
\end{equation} 
to be the probability that state $\Ss_i$ occurs. Let us apply it to our four-element example from the previous discussion:
$$
12 \ \vert \ 34 \quad \longrightarrow \quad 124 \ \vert \ 3 \quad \longleftarrow \quad 13 \ \vert \ 24.
$$
We obtain three possible atomic refinement routes supporting respectively 8, 14, and 8 temporal states, with the following probabilities:

\medskip

\begin{tabular}{lll}
refinement route \hspace{1cm} & number of temporal states \hspace{1cm} & probability \\
\hline
& & \\
$12 \mid 3 \mid 4$ & 8 & 30.6\% \\
 & & \\
 $14 \mid 2 \mid 3$ & 14 & 38.8\% \\
 & & \\
 $24 \mid 1 \mid 3$ & 8 & 30.6\% 
\end{tabular} 

\medskip

The intermediate partition $14 \mid 2 \mid 3$ is favoured precisely because it generates more possibilities for temporal structure: the temporal configuration generates possibilities for spatial expansion, but the choice of spatial expansion is influenced by the temporal possibilities it in turn generates. The reciprocity between space and time now extends to the probability assignement itself. 

There are variations on this assignement of probabilities. For example, rather than weighting the refinement route by the entropy of the resulting spatial state, we could weight it by the increase in entropy:
$$
\Delta \Hh_i = \Hh (\Ss_i) - \Hh (\Ss ).
$$
Then set 
$$
p_i = \frac{\Delta \Hh_i}{\sum_{j = 1}^k \Delta \Hh_j}\,.
$$
In our example, the original entropy is 2 bits, since there are four acyclic orientations of the original blue graph. The two probabiity laws then give:

\medskip

\begin{tabular}{lrrrr}
\hline
\shortstack[l]{Intermediate\\partition} &
\shortstack{Entropy\\(bits)} &
\shortstack{Entropy increase\\(bits)} &
\shortstack{Entropy\\weighting} &
\shortstack{Increase\\weighting} \\
\hline& & & & \\
$12 \ \vert \ 3 \vert \ 4$ & 3 & 1 & 30.6\% & 26.3\% \\
& & & & \\
$14 \ \vert \ 2 \vert \ 3$ & 3.807 & 1.807 & 38.8\% & 47.5\% \\
& & & & \\
$24 \ \vert \ 1 \vert \ 3$ & 3 & 1 & 30.6\% & 26.3\% \\
\end{tabular} 

\medskip

The first rule favours the capacity of the resulting configuration to support temporal states, whereas the second favours the creation of new capacity. One drawback of the second rule is that it assigns zero probability to refinements that generate no additional temporal possibilities. Both rules also require a convention when their normalising denominator vanishes.

Finally, we consider the situation in which previous temporal choices are preserved. In our example, suppose the arrows
$$
A \quad \longrightarrow \quad B \quad \longleftarrow \quad C
$$ are fixed. Instead of couting all possible orientations of the enlarged blue graph, we count only those extending this particular configuration. the numbers of available temporal extension are then respectively
$$
2, \qquad 4, \qquad 2,
$$
with corresponding entropies 
$$
1, \qquad 2, \qquad 1\,.
$$
Applying the probability rule \eqref{prob1} to these conditional entropies gives the distribution
$$
p_1 = \frac{1}{4}, \qquad p_2 = \frac{1}{2}, \qquad p_3 = \frac{1}{4}\,.
$$

This latter model has a philosophical affinity with Zurek's quantum Darwinism \cite{ZurekQD}, particularly his emphasis on the survival of certain states and the proliferation of records of those states throughout an environment. Although our model does not yet contain a quantum environment, superposition or decoherence, we see how certain configurations might be favoured on account of their capacity to sustain further structure.

\bigskip

Let us take stock of the key notions introduced above.

\bigskip

\begin{tabular} {ll}
\bf{Principle} & \bf{Mathematical expression} \\
\hline
& \\
Spatial consistency & Accessibiility along red edges \\
& \\
Temporal consistency & Acyclicity of blue orientations \\
& \\
Propagation & Joins over incoming neighbourhoods \\
& \\
Irreversibility of spatial expansion & $\Ss \subseteq \Ss'$ \\
& \\
Conservation of information & $J(\Ss') = J(\Ss)$ \\
& \\
Enotropy increase &  $\Hh (\Ss') \geq \Hh (\Ss )$ \\
& \\
Temporal choice & Probability of admissible orentations \\
& \\
Spatial choice & Probability on atomic refinement routes 
\end{tabular}

\bigskip

\section{Measure and refinement dynamics} \label{sec6} 

We have established a combinatorial model that exists independently of measure, with its own propagation mechanism, conservation law, entropy and possibilities for choice.
Measure can be introduced into this mathematical structure. There is, however, an important distinction between the two kinds of probability that arise:
\begin{itemize}
\item \textbf{Probabilities of configurations:} the probabilities attached to temporal orientations and choices of spatial refinement paths, discussed above.
\item \textbf{Measures within configurations:} probability measures on the $\sigma$-algebras represented by the vertices of a spatial state.
\end{itemize}

\subsection{Two refinement routes}
Let us stay with the four-element universe and write
\[
\begin{aligned}
A&=12\mid34,\\
B&=12\mid3\mid4,\\
C&=1\mid2\mid34,\\
D&=1\mid2\mid3\mid4.
\end{aligned}
\]
These give two atomic refinement paths with a common initial and terminal partition, as illustrated below. 
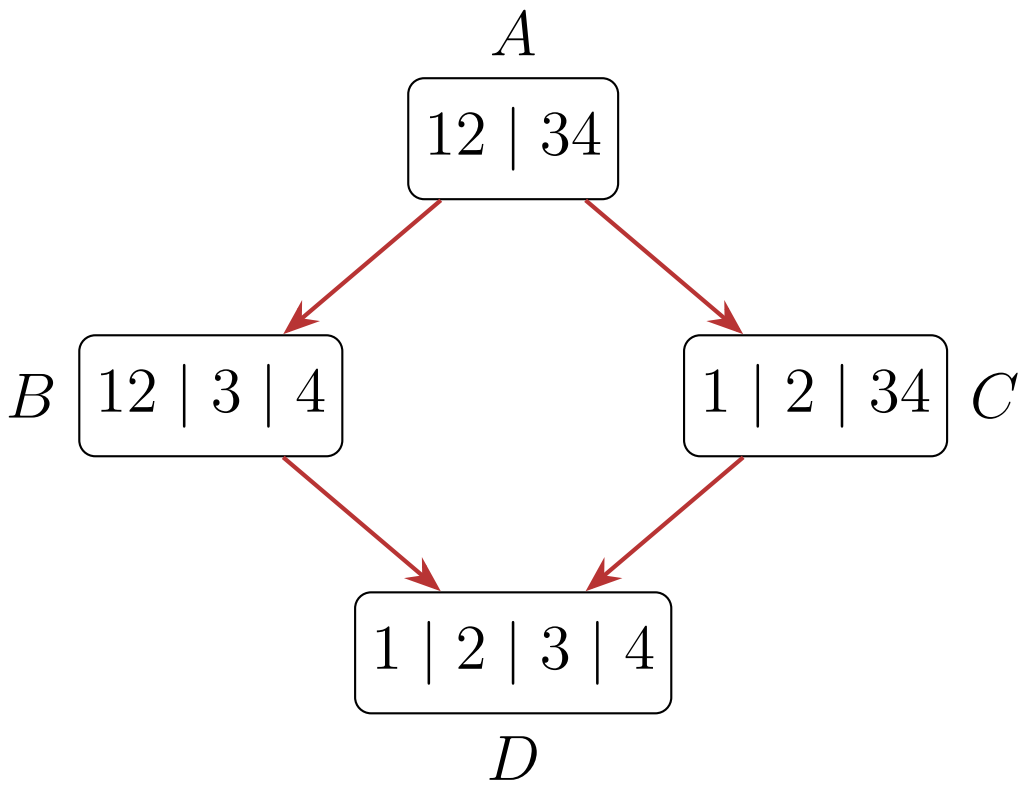
\begin{center}
\begin{tikzpicture}
\node[state,label=above:$A$] (a) at (0,0) {$12\mid34$};
\node[state,label=left:$B$] (b) at (-2,-1.7) {$12\mid3\mid4$};
\node[state,label=right:$C$] (c) at (2,-1.7) {$1\mid2\mid34$};
\node[state,label=below:$D$] (d) at (0,-3.4) {$1\mid2\mid3\mid4$};
\draw[space] (a)--(b);\draw[space] (a)--(c);
\draw[space] (b)--(d);\draw[space] (c)--(d);
\end{tikzpicture}

{\small\itshape Two atomic refinement paths with a common initial and terminal partition.}
\end{center}

\medskip

Suppose our initial measure on $A$ is given by
\[
\mu_A(12)=\mu_A(34)=\frac12.
\]
Along the first route, we might choose
\[
\mu_B(12)=\frac12,\quad
\mu_B(3)=\frac14,\quad 
\mu_B(4)=\frac14.
\]
Along the second route, suppose we choose
\[
\mu_C(1)=\frac13,\quad
\mu_C(2)=\frac16,\quad
\mu_C(34)=\frac12.
\]
Both are valid extensions of the original measure.
But if we now extend $\mu_B$ to $D$ by assigning probability $1/4$ to each singleton, that extension conflicts with the measure already assigned to $C$.
On the other hand, there is precisely one measure on $D$ consistent with both intermediate measures:
\[
\mu_D=\left(\frac13,\frac16,\frac14,\frac14\right).
\]

\medskip

\noindent \textbf{The presence of multiple refinement paths can turn an otherwise non-unique extension into a unique one.}

\medskip

The uniqueness does not arise from an externally imposed symmetry or an arbitrary axiom. It arises from the requirement of consistency between different parts of the refinement graph, once the intermediate measures have been prescribed.

Strictly speaking, in this particular example a common extension is always possible if the two intermediate measures agree on $A$. It is the premature selection of a conflicting measure on $D$ that makes the other route impossible.
But there are configurations in which no common extension exists at all.

\subsection{Impossibility and non-commutativity}
Consider the five-element example:
\[
A=123\mid45,\qquad B=12\mid345.
\]
Suppose we assign measures independently to these two partitions:
\medskip

\begin{center}
\begin{tabular}{cccc}
\toprule
Atoms of $A$ & Measure & Atoms of $B$ & Measure\\ \midrule
$123$ & $0.3$ & $12$ & $0.6$\\
$45$ & $0.7$ & $345$ & $0.4$\\ \bottomrule
\end{tabular}
\end{center}

\medskip
\noindent Both measures are valid probability measures. Both extend the measure on the trivial partition.
However, their join is
\[
A\vee B=12\mid3\mid45.
\]
Let $x,y,z$ be the respective probabilities of these three atoms. Consistency requires
\[
\begin{aligned}
x+y&=0.3,\\
z&=0.7,\\
x&=0.6,\\
y+z&=0.4.
\end{aligned}
\]
Solving gives
\[
x=0.6,\qquad y=-0.3,\qquad z=0.7.
\]
There is no probability measure satisfying these conditions.
Note that the obstruction is connected to the missing corner in our intersection table:
\medskip
\begin{center}
\begin{tabular}{c|cc|c}
 & $12$ & $345$ & Total\\ \hline
$123$ & $0.6$ & \textcolor{spatial}{$-0.3$} & $0.3$\\
$45$ & $\emptyset$ & $0.7$ & $0.7$\\ \hline
Total & $0.6$ & $0.4$ & $1$
\end{tabular}

\medskip

{\small\itshape The prescribed row and column sums force a negative probability.}
\end{center}
The non-commutativity of the partitions permits a genuine obstruction to the existence of a common measure.

\begin{proposition} If two partitions commute, then any two probability measures on their associated $\sigma$-algebras which agree on their meet admit a common extension to their join.
\end{proposition} 

\begin{proof} The proof follows immediately from our characterisation of commuting partitions. Within each atom $M$ of the meet, every constituent atom $a$ of $A$ intersects every constituent atom $b$ of $B$.

We can therefore define
\[
\mu(a\cap b)=\frac{\mu_A(a)\mu_B(b)}{\mu(M)}
\]
for constituent atoms $a,b\subseteq M$, whenever $\mu(M)>0$, assigning zero when $\mu(M)=0$; here $\mu(M)$ denotes the common mass assigned by the two measures.
Summing over the constituent atoms recovers the original measures.

\end{proof} 

Conversely, if two partitions do not commute, one can construct measures agreeing on their meet that admit no common extension, by concentrating mass on two disjoint atoms lying within the same atom of the meet.

Thus we have the following characterisation:
\[
\boxed{\begin{gathered}
 A\text{ and }B\text{ commute}\\
 \Updownarrow\\
 \text{Every pair of measures agreeing on the meet}\\
 \text{admits a common extension to the join.}
\end{gathered}}
\]

\medskip
Commutativity, which until now has been defined purely in terms of equivalence relations, acquires a precise measure-theoretic interpretation.

\subsection{A remark on the four-element universe}
There is nevertheless a further subtlety. Pairwise compatibility does not guarantee collective compatibility.

Consider once more the three commuting partitions:
\[
A=12\mid34,\quad B=13\mid24,\quad C=14\mid23.
\]
Suppose
\[
\mu_A(12)=a,\quad\mu_B(13)=b,\quad\mu_C(14)=c.
\]
Writing $p_i$ for the probability of the singleton $i$, any common extension must satisfy
\[
\begin{aligned}
p_1+p_2&=a,\\
p_1+p_3&=b,\\
p_1+p_4&=c,\\
p_1+p_2+p_3+p_4&=1.
\end{aligned}
\]
These equations determine the probabilities uniquely:
\[
\begin{aligned}
p_1&=\frac{a+b+c-1}{2},\\
p_2&=\frac{1+a-b-c}{2},\\
p_3&=\frac{1-a+b-c}{2},\\
p_4&=\frac{1-a-b+c}{2}.
\end{aligned}
\]
For example, if $a=b=c=1/2$, the unique common measure is the uniform measure.
But if $a=b=c=1/5$, then
\[
p_1=-\frac15,\qquad p_2=p_3=p_4=\frac25,
\]
and no common measure exists, even though the three partitions commute pairwise and any two of their measures can be extended to their join.

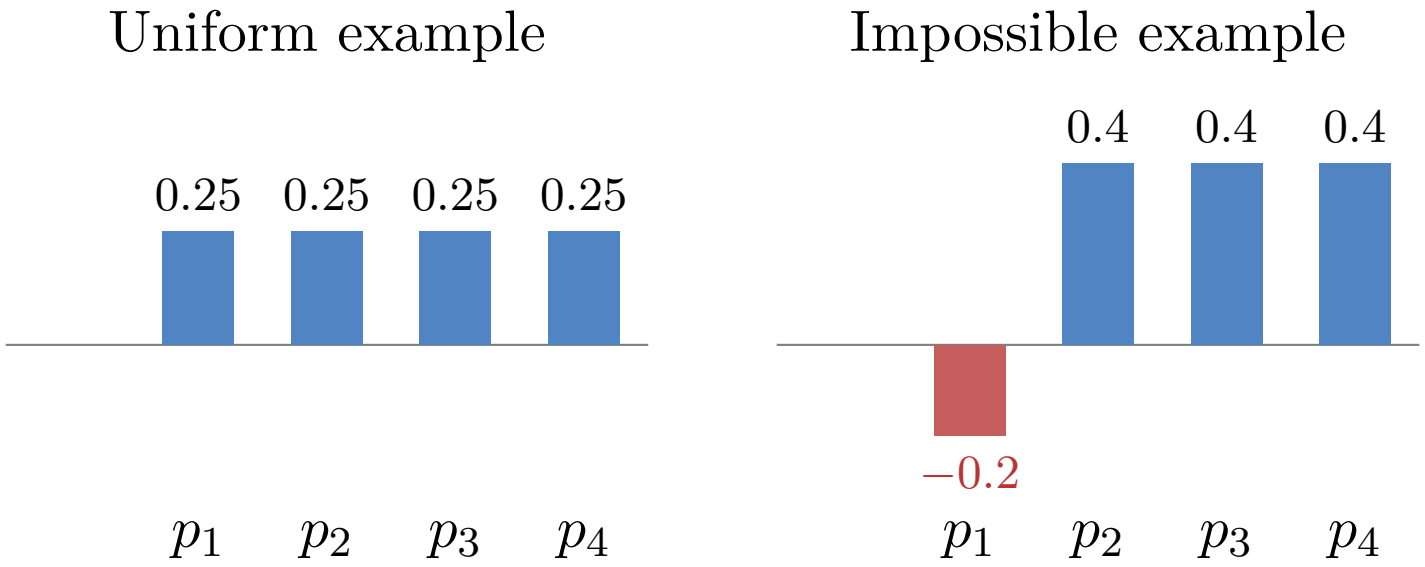
\begin{center}
\begin{tikzpicture}[x=0.85cm,y=3cm]
\foreach \offset/\first/\rest/\heading in {0/0.25/0.25/{Uniform example},6/-0.2/0.4/{Impossible example}}{
\begin{scope}[xshift=\offset*0.85cm]
\draw[gray] (-0.5,0)--(4.5,0);
\node[figlabel] at (2,.68) {\heading};
\foreach \i/\v in {1/\first,2/\rest,3/\rest,4/\rest}{
\pgfmathsetmacro{\leftx}{\i-.28}
\pgfmathsetmacro{\rightx}{\i+.28}
\ifdim\v pt<0pt
\fill[spatial!80] (\leftx,0) rectangle (\rightx,\v);
\node[below,font=\scriptsize,text=spatial] at (\i,\v) {$\v$};
\else
\fill[temporal!80] (\leftx,0) rectangle (\rightx,\v);
\node[above,font=\scriptsize] at (\i,\v) {$\v$};
\fi
\node[font=\small] at (\i,-.43) {$p_{\i}$};
}
\end{scope}}
\end{tikzpicture}

{\small\itshape Two choices of prescribed masses: a unique common measure and an impossible common extension.}
\end{center}
Curiously, this is precisely the sort of spatial configuration that is static under our propagation algorithm. It has no blue edges, yet it possesses a non-trivial measure-theoretic consistency problem.



\subsection{Measure-extension}
Given a spatial state $S$, suppose measures have been prescribed on some of its vertices. We seek a measure on its total informational content,
\[
J(S)=\bigvee_{A \in V(S)}A,
\]
whose restrictions recover all the prescribed measures.

If $J(S)$ has $m$ atoms, the problem reduces to finding a vector
\[
(p_1,\ldots,p_m)
\]
satisfying
\[
p_i\geq0,\qquad \sum_{i=1}^{m}p_i=1,
\]
together with the linear constraints imposed by the prescribed measures.

The space of solutions is a convex polytope, possibly empty.
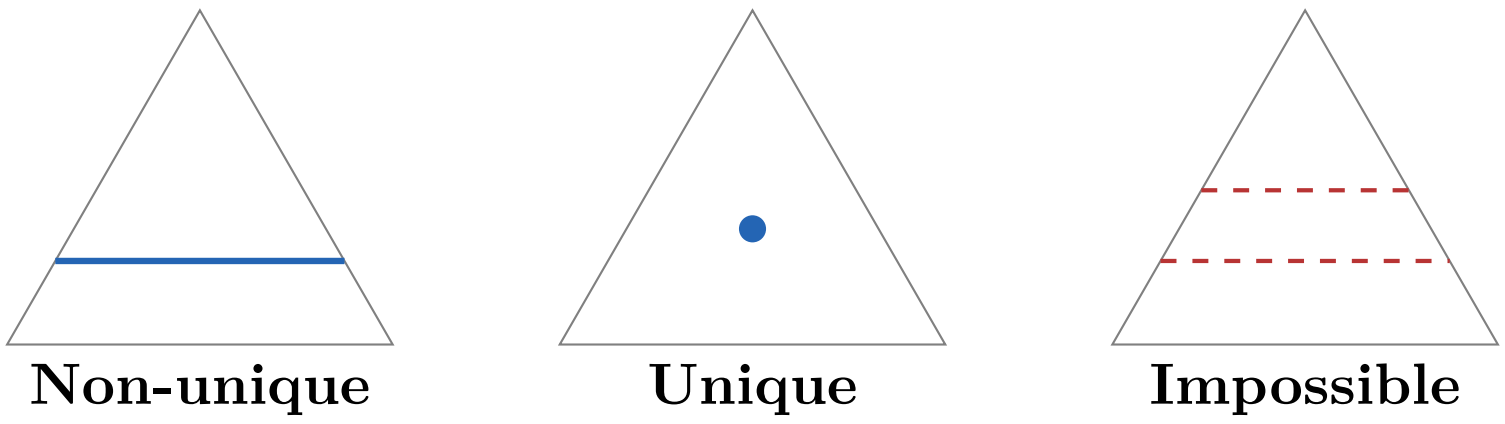
\begin{center}
\begin{tikzpicture}[scale=.85]
\foreach \offset/\heading in {0/{Non-unique},4.3/{Unique},8.6/{Impossible}}{
\begin{scope}[xshift=\offset cm]
\draw[gray] (0,0)--(3,0)--(1.5,2.6)--cycle;
\node[figlabel,font=\small\bfseries] at (1.5,-.35) {\heading};
\end{scope}}
\draw[temporal,very thick] (.375,.65)--(2.625,.65);
\begin{scope}[xshift=4.3cm]
\fill[temporal] (1.5,.9) circle (3pt);
\end{scope}
\begin{scope}[xshift=8.6cm]
\draw[spatial,dashed,thick] (.375,.65)--(2.625,.65);
\draw[spatial,dashed,thick] (.6923,1.2)--(2.3077,1.2);
\end{scope}
\end{tikzpicture}

{\small\itshape Illustrative intersections of the probability simplex with linear constraints:\\ a segment of solutions, a single solution, or inconsistent constraints.}
\end{center}

We also have an interesting consequence of our conservation theorem:
\[
J(S')=J(S).
\]
Under propagation, the space on which we seek the common measure remains fixed. But as new vertices acquire prescribed measures, the number of constraints may increase.

If earlier assignments are retained, the polytope of admissible measures can only become smaller.
Writing $\mathscr{M}(S)$ for this polytope (with the prescribed measure data understood), we obtain
\[
\boxed{\mathscr{M}(S')\subseteq\mathscr{M}(S).}
\]
This does not mean that propagation alone adds constraints: the new vertices must actually acquire measure assignments that are not already determined by the existing ones.
But subject to that qualification, we have two processes with opposite tendencies:

\medskip

\begin{center}
\begin{tabular}{@{}p{.59\linewidth}p{.33\linewidth}@{}}
\toprule Quantity & Behaviour under expansion\\ \midrule
Total informational content $J(S)$ & Conserved\\
Number of possible temporal configurations & Non-decreasing\\
Combinatorial entropy $\mathscr{H}(S)$ & Non-decreasing\\
Set of admissible common measures $\mathscr{M}(S)$ & Non-increasing by inclusion\\ \bottomrule
\end{tabular}
\end{center}

\medskip

As the spatial structure grows richer, the possible temporal structures proliferate, while the accumulated measure constraints may progressively determine a unique measure.

\subsection{A two-qubit example} We illustrate these considerations with an example drawn from quantum mechanics, although no knowledge of quantum mechanics is required for the measure-theoretic argument

Let
\[
\Omega=\{00,01,10,11\}
\]
and consider a normalised two-qubit pure state
\[
|\psi\rangle=\alpha|00\rangle+\beta|01\rangle+
\gamma|10\rangle+\delta|11\rangle.
\]
For measurement in the computational basis, the Born rule gives
\[
\begin{aligned}
p_{00}&=|\alpha|^2,\\
p_{01}&=|\beta|^2,\\
p_{10}&=|\gamma|^2,\\
p_{11}&=|\delta|^2.
\end{aligned}
\]
If we know these four probabilities, then we know the measure on every partition of $\Omega$.

But suppose all we know is the probability that at least one qubit is in state $1$:
\[
\mu(\{01,10,11\})=q.
\]
We have a measure on the two-atom partition
\[
A=00\mid(01,10,11).
\]
Now refine it to
\[
B=00\mid(01,10)\mid11.
\]
The extended measure must have the form
\[
\begin{aligned}
\mu_B(00)&=1-q,\\
\mu_B(01,10)&=q-t,\\
\mu_B(11)&=t,
\end{aligned}
\]
where $0\leq t\leq q$.
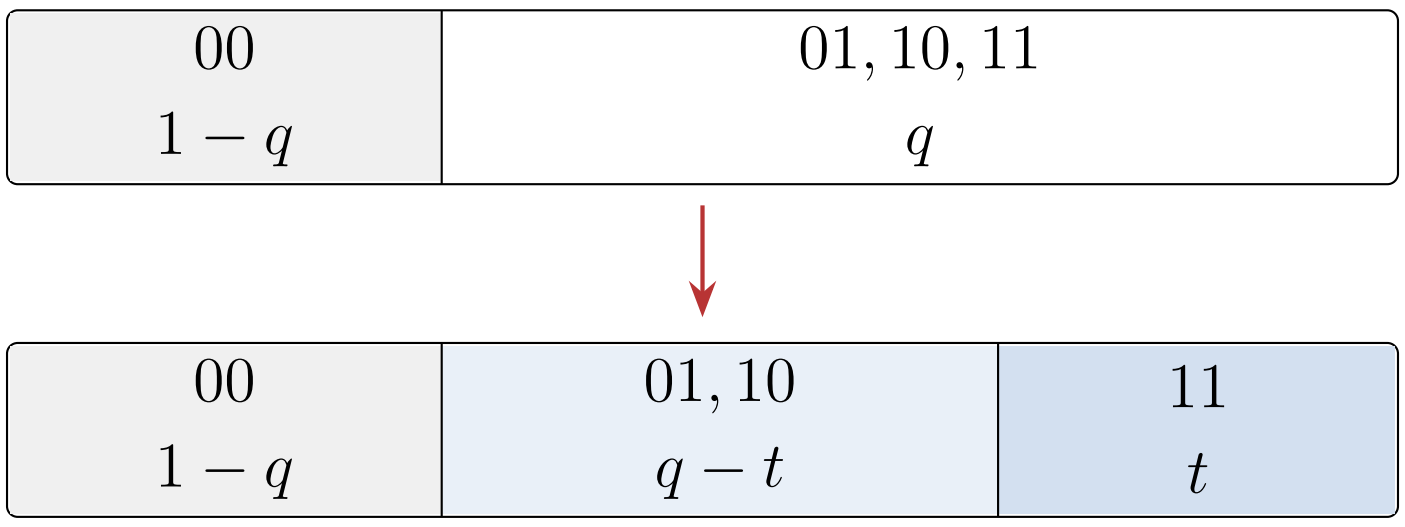
\begin{center}
\begin{tikzpicture}[x=1.15cm,y=1cm]
\draw[rounded corners=2pt] (0,0) rectangle (8,1.15);
\fill[gray!12] (.02,.02) rectangle (2.5,1.13);
\draw (2.5,0)--(2.5,1.15);
\node[align=center] at (1.25,.575) {$00$\\$1-q$};
\node[align=center] at (5.25,.575) {$01,10,11$\\$q$};
\draw[space] (4,-.14)--(4,-.88);
\draw[rounded corners=2pt] (0,-2.2) rectangle (8,-1.05);
\fill[gray!12] (.02,-2.18) rectangle (2.5,-1.07);
\fill[temporal!10] (2.5,-2.18) rectangle (5.7,-1.07);
\fill[temporal!20] (5.7,-2.18) rectangle (7.98,-1.07);
\draw (2.5,-2.2)--(2.5,-1.05);\draw (5.7,-2.2)--(5.7,-1.05);
\node[align=center] at (1.25,-1.625) {$00$\\$1-q$};
\node[align=center] at (4.1,-1.625) {$01,10$\\$q-t$};
\node[align=center] at (6.85,-1.625) {$11$\\$t$};
\end{tikzpicture}

{\small\itshape The refinement introduces a distinction whose probability is not determined by the original measure.}
\end{center}
Except in the degenerate case $q=0$, there is a continuum of possible extensions.

But suppose we also know the probabilities of the two individual qubits being in state $1$:
\[
\begin{aligned}
r&=p_{10}+p_{11},\\
s&=p_{01}+p_{11}.
\end{aligned}
\]
Then, 
\[
\begin{aligned}
p_{00}&=1-q,\\
p_{01}&=q-r,\\
p_{10}&=q-s,\\
p_{11}&=r+s-q.
\end{aligned}
\]
The measure is now uniquely determined, provided these quantities are all non-negative. Otherwise the three pieces of information are mutually inconsistent.

The two-qubit example thus illustrates all three possibilities: an extension may exist without being unique, it may be unique, or it may fail to exist.

\section{A five-element example of refinement propagation} \label{sec7} 

The four-element universe is sufficient to illustrate the basic concepts, but a five-element universe provides a particularly economical example of growth over several stages. There are three successive stages of strict spatial expansion, starting with four vertices and terminating with nine of the 52 possible partitions. The spatial state continues to expand even after the discrete partition has appeared.

For this example we preserve all previously selected blue orientations, apply the join rule to every existing vertex, and select one atomic refinement path for each propagated refinement. We retain all the vertices and red edges already present. If an appropriate path is already present, we may use it again without enlarging the graph. Even when the partition $A^+$ already belongs to $\Ss$,
there may be no directed path in $\Ss$ connecting $A$
to $A^+$. Propagation may therefore enlarge the spatial
state by introducing such a path.
We do not require spatial states to be induced subgraphs:
the presence of two vertices in $\Ss$ does not imply
the presence of every atomic refinement edge connecting
them in $\Gamma_R$.

\subsection{The initial spatial state}

Let $\Omega=\{1,2,3,4,5\}$, and take
\[
\begin{aligned}
 P_0&=12345, & A&=1234\mid5,\\
 B&=12\mid345, & C&=13\mid245.
\end{aligned}
\]
The initial spatial state $S_0$ consists of the three atomic refinements of $P_0$ giving $A,B,C$. Now $B$ and $C$ commute, but neither commutes with $A$. Let us select the temporal orientation
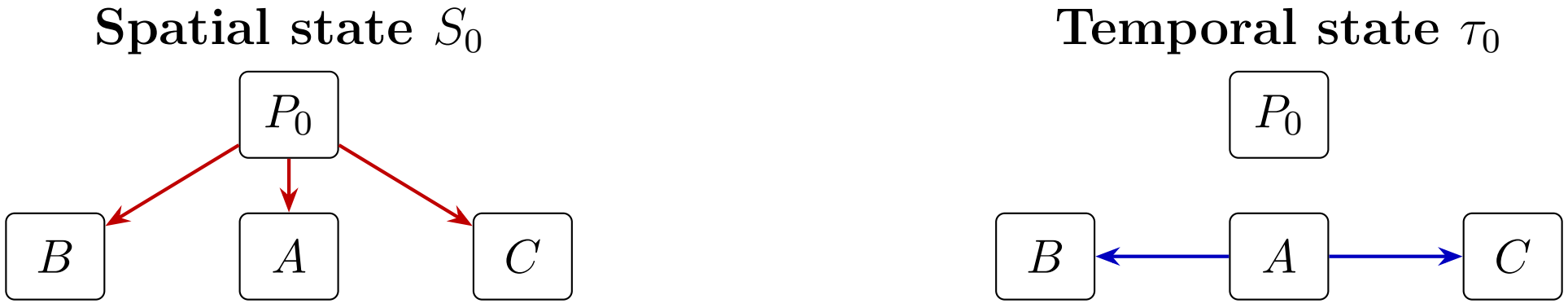
\[
 B\longleftarrow A\longrightarrow C.
\]

\begingroup
\tikzset{
 rdexamplevertex/.style={draw,rounded corners=2pt,fill=white,
   minimum width=8mm,minimum height=7mm,inner sep=2pt,font=\small},
 rdexamplered/.style={red!75!black,thick,-{Stealth[length=2mm]}},
 rdexampleblue/.style={blue!75!black,thick,-{Stealth[length=2mm]}}
}
\newcommand{\rdexamplevertices}[1]{%
 \node[rdexamplevertex] (P0) at (0,0) {$P_0$};
 \node[rdexamplevertex] (B) at (-1.9,-1.15) {$B$};
 \node[rdexamplevertex] (A) at (0,-1.15) {$A$};
 \node[rdexamplevertex] (C) at (1.9,-1.15) {$C$};
 \ifnum#1>0\relax
   \node[rdexamplevertex] (D) at (-1.9,-2.3) {$D$};
   \node[rdexamplevertex] (E) at (1.9,-2.3) {$E$};
 \fi
 \ifnum#1>1\relax
   \node[rdexamplevertex] (F) at (1.9,-3.45) {$F$};
   \node[rdexamplevertex] (Pstar) at (0,-4.6) {$P_*$};
 \fi
 \ifnum#1>2\relax
   \node[rdexamplevertex] (G) at (-1.9,-3.45) {$G$};
 \fi
}
\newcommand{\rdexamplerededges}[1]{%
 \foreach \v in {A,B,C}{\draw[rdexamplered] (P0)--(\v);}
 \ifnum#1>0\relax
   \draw[rdexamplered] (B)--(D);
   \draw[rdexamplered] (C)--(E);
 \fi
 \ifnum#1>1\relax
   \draw[rdexamplered] (E)--(F);
   \draw[rdexamplered] (F)--(Pstar);
 \fi
 \ifnum#1>2\relax
   \draw[rdexamplered] (D)--(G);
   \draw[rdexamplered] (G)--(Pstar);
 \fi
}
\newcommand{\rdexampleblueedges}[1]{%
 \draw[rdexampleblue] (A)--(B);
 \draw[rdexampleblue] (A)--(C);
 \ifnum#1>0\relax
   \draw[rdexampleblue] (D)--(C);
   \draw[rdexampleblue] (B)--(E);
 \fi
 \ifnum#1>1\relax
   \draw[rdexampleblue] (D)--(F);
   \draw[rdexampleblue] (F) to[bend left=12] (B);
 \fi
 \ifnum#1>2\relax
   \draw[rdexampleblue] (F)--(G);
   \draw[rdexampleblue] (G)--(E);
   \draw[rdexampleblue] (G) to[bend right=12] (C);
 \fi
}
\newcommand{\rdexamplepair}[1]{%
 \par\begin{center}
 \begin{minipage}[t]{.46\linewidth}\centering
 \textbf{Spatial state $S_{#1}$}\par\smallskip
 \begin{tikzpicture}
 \rdexamplevertices{#1}
 \rdexamplerededges{#1}
 \end{tikzpicture}
 \end{minipage}\hfill
 \begin{minipage}[t]{.46\linewidth}\centering
 \textbf{Temporal state $\tau_{#1}$}\par\smallskip
 \begin{tikzpicture}
 \rdexamplevertices{#1}
 \rdexampleblueedges{#1}
 \end{tikzpicture}
 \end{minipage}\par
 \end{center}%
}

\rdexamplepair{0}

\medskip

\begin{center} 
\noindent\textit{Initial spatial state and selected temporal orientation.} 
\end{center} 

The vertices denote the partitions specified above; the red and blue graphs have the same vertices, with the same positions. In subsequent diagrams new vertices are added, but old vertices retain their positions. Crossings of blue edges are not additional vertices.

\subsection{First propagation}

The incoming neighbourhoods of $B$ and $C$ both consist of $A$. Consequently,
\[
\begin{aligned}
 B^+&=A\vee B=12\mid34\mid5=D,\\
 C^+&=A\vee C=13\mid24\mid5=E.
\end{aligned}
\]
Both refinements are atomic. The partitions $D$ and $E$ commute with one another, but $D$ is incompatible with $C$, and $E$ is incompatible with $B$. These are the only new incompatibilities. We choose the new temporal orientations
\[
 D\longrightarrow C,\qquad B\longrightarrow E.
\]
Together with the existing blue arrows, these constitute an acyclic orientation. We now have six vertices.

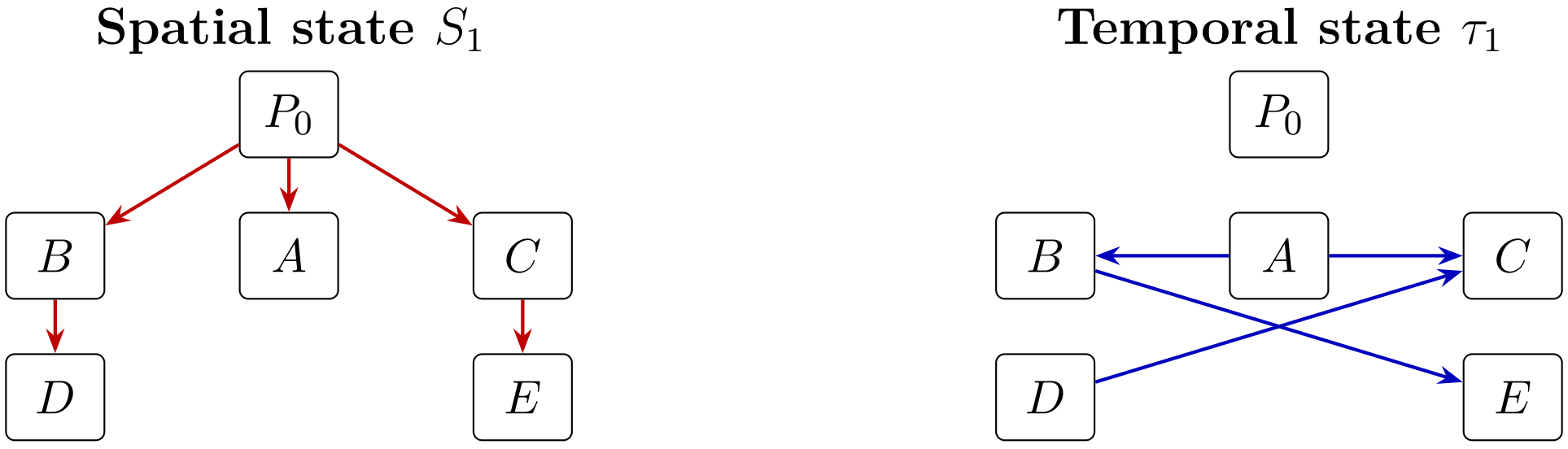
\rdexamplepair{1}
\medskip
\begin{center}
\noindent\textit{First expansion: the appearance of $D$ and $E$ introduces two new incompatibilities.}
\end{center} 

\subsection{Second propagation}

The incoming neighbourhood of $C$ has been enlarged:
\[
 N^-_{\tau_1}(C)=\{A,D\}.
\]
Hence
\[
 C^+=C\vee A\vee D=1\mid2\mid3\mid4\mid5=P_*.
\]
Similarly,
\[
 E^+=E\vee B=P_*.
\]
Neither of these refinements is atomic. We can choose paths which share a common portion, incorporating the existing partition $E$:
\[
 C\longrightarrow E\longrightarrow F\longrightarrow P_*,
 \qquad F=1\mid24\mid3\mid5.
\]
The genuinely new red edges are $E\longrightarrow F$ and $F\longrightarrow P_*$. The discrete partition introduces no new incompatibilities, but the intermediate partition $F$ does. It is incompatible with $D$ and $B$. Let us choose
\[
 D\longrightarrow F\longrightarrow B.
\]
Again the entire temporal configuration remains acyclic. We now have eight vertices.

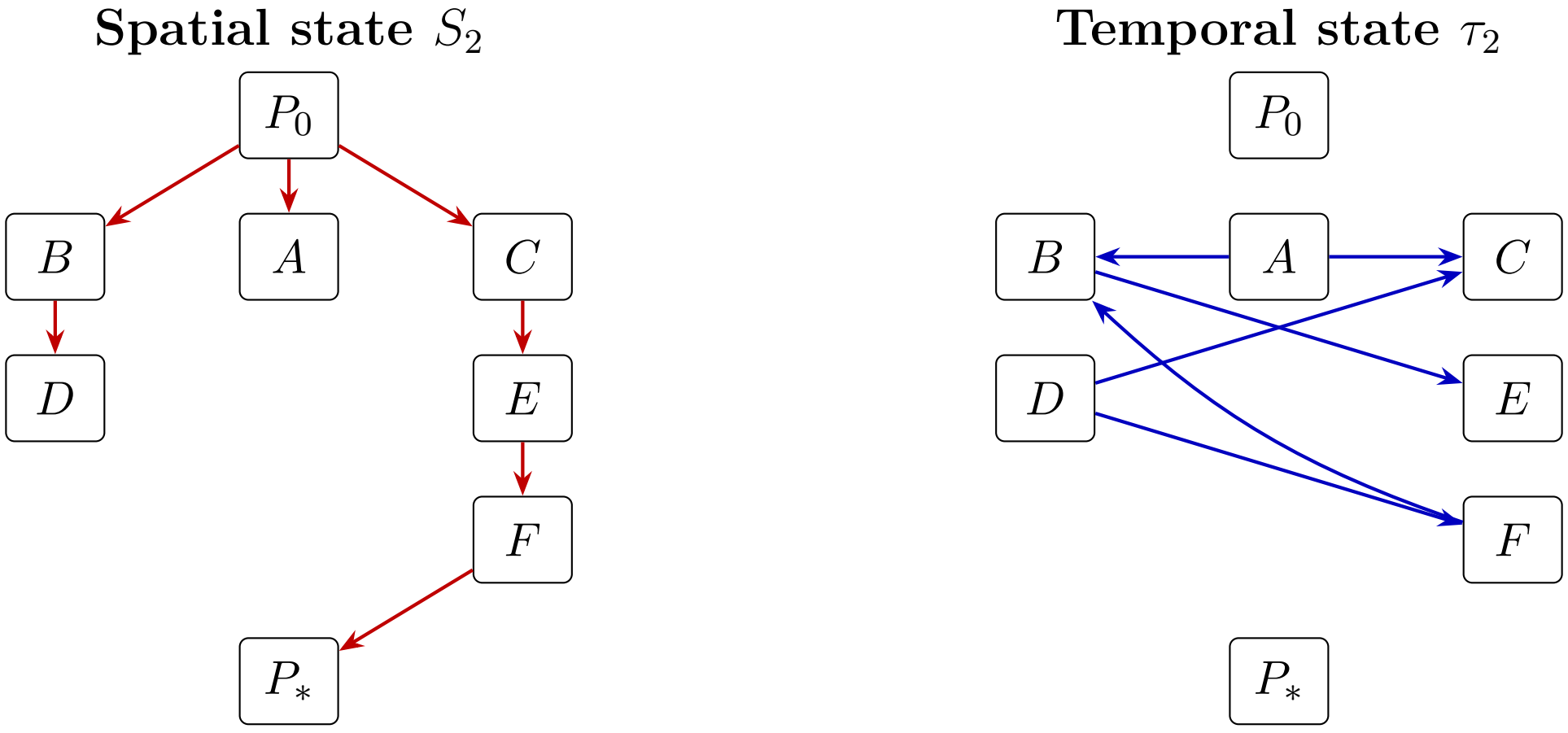
\rdexamplepair{2}
\noindent\textit{Second expansion: the discrete partition has appeared, but the intermediate partition $F$ generates two further blue edges.}

\subsection{Third propagation}

The incoming neighbourhood of $B$ has changed. It now contains both $A$ and $F$. Consequently,
\[
 B^+=B\vee A\vee F=P_*.
\]
Although the discrete partition already belongs to our spatial state, the atomic refinement path connecting $B$ to it is not yet present. We select the path
\[
 B\longrightarrow D\longrightarrow G\longrightarrow P_*,
 \qquad G=1\mid2\mid34\mid5.
\]
Thus a further vertex appears, even though we have already attained the discrete partition elsewhere in the graph. The new partition $G$ introduces three further incompatibilities, which we orient as
\[
 F\longrightarrow G,\qquad G\longrightarrow E,\qquad
 G\longrightarrow C.
\]
These orientations are again consistent with acyclicity. We now have nine vertices.

\subsection{The final configuration}

Here are the two resulting graphs, separated as for the complete four-element universe.

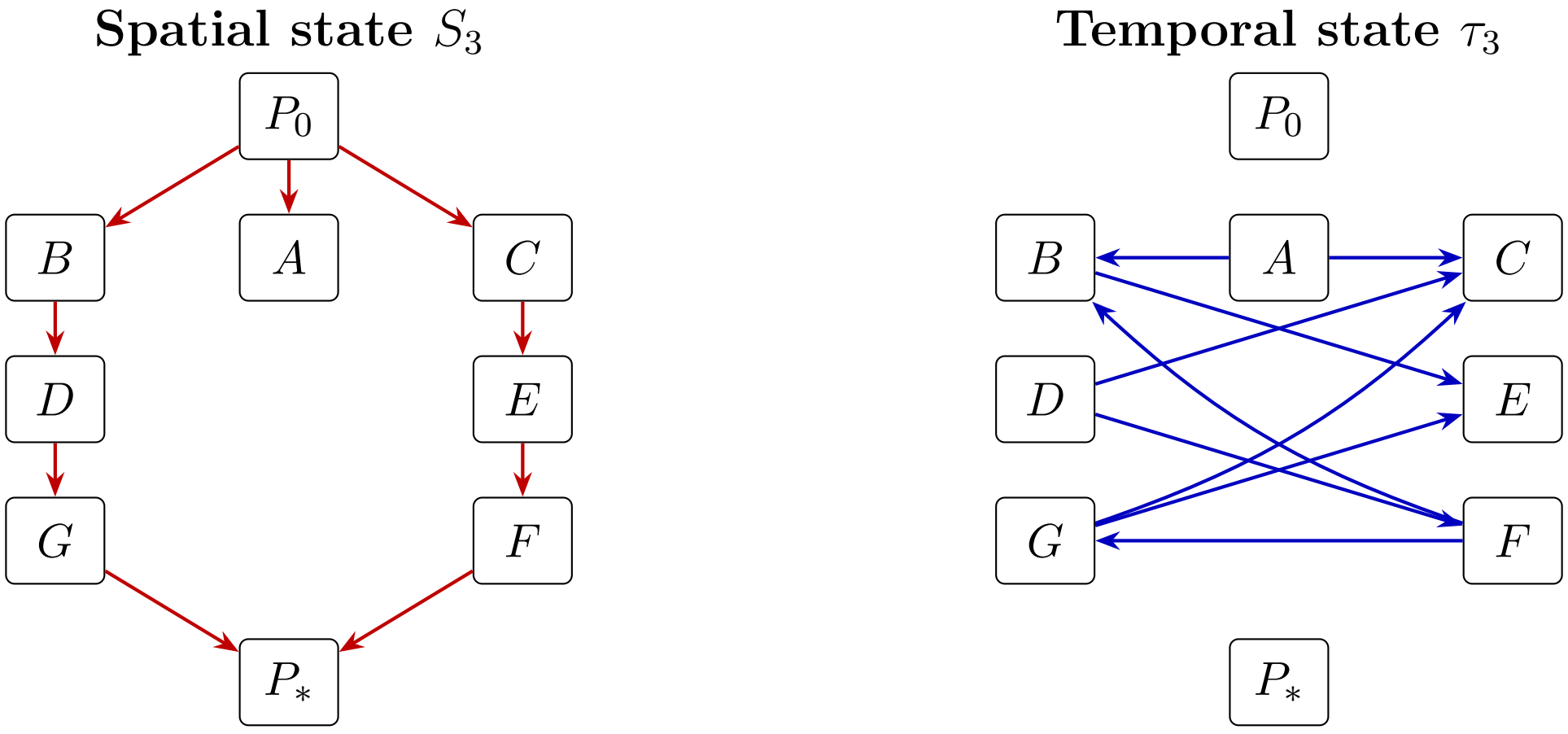
\rdexamplepair{3}
\medskip
\noindent\textit{Final configuration: nine vertices, nine red edges and nine oriented blue edges.}
\endgroup

\medskip

For convenience, the complete list of partitions in the final configuration is
\begin{center}
\begin{tabular}{@{}ll@{\qquad}ll@{}}
\toprule
Vertex & Partition & Vertex & Partition\\
\midrule
$P_0$ & $12345$ & $D$ & $12\mid34\mid5$\\
$A$ & $1234\mid5$ & $E$ & $13\mid24\mid5$\\
$B$ & $12\mid345$ & $F$ & $1\mid24\mid3\mid5$\\
$C$ & $13\mid245$ & $G$ & $1\mid2\mid34\mid5$\\
 & & $P_*$ & $1\mid2\mid3\mid4\mid5$\\
\bottomrule
\end{tabular}
\end{center}
A convenient way of verifying acyclicity is to observe that every blue arrow respects the following linear ordering:
\[
 A,\ D,\ F,\ B,\ G,\ E,\ C.
\]
The initial and discrete partitions are omitted from this ordering since they have no blue edges. The complete sets of new blue arrows at each stage are those listed in the discussion; no blue arrow has been reversed.

\subsection{Stabilisation}

At this point every propagated refinement is already present, and every required join can be reached by an existing atomic refinement path. Explicitly, the incoming neighbourhoods and propagated joins in the final configuration are as follows:
\begin{center}
\begin{tabular}{@{}lll@{}}
\toprule
Vertex & Incoming neighbourhood & Propagated join\\
\midrule
$P_0$ & $\emptyset$ & $P_0$\\
$A$ & $\emptyset$ & $A$\\
$B$ & $\{A,F\}$ & $P_*$\\
$C$ & $\{A,D,G\}$ & $P_*$\\
$D$ & $\emptyset$ & $D$\\
$E$ & $\{B,G\}$ & $P_*$\\
$F$ & $\{D\}$ & $P_*$\\
$G$ & $\{F\}$ & $P_*$\\
$P_*$ & $\emptyset$ & $P_*$\\
\bottomrule
\end{tabular}
\end{center}
The graph is therefore stable with respect to the selected temporal orientation: under the one-path rule, using existing paths when available, another propagation leaves it unchanged. This does not claim stability under every possible selection of further paths or a resetting of the temporal orientations.

The entire development can be summarised as follows:
\begin{center}
\begin{tabular}{@{}llrrr@{}}
\toprule
Spatial state & New vertices & Total vertices & Red edges & Blue edges\\
\midrule
$S_0$ & $P_0,A,B,C$ & 4 & 3 & 2\\
$S_1$ & $D,E$ & 6 & 5 & 4\\
$S_2$ & $F,P_*$ & 8 & 7 & 6\\
$S_3$ & $G$ & 9 & 9 & 9\\
\bottomrule
\end{tabular}
\end{center}

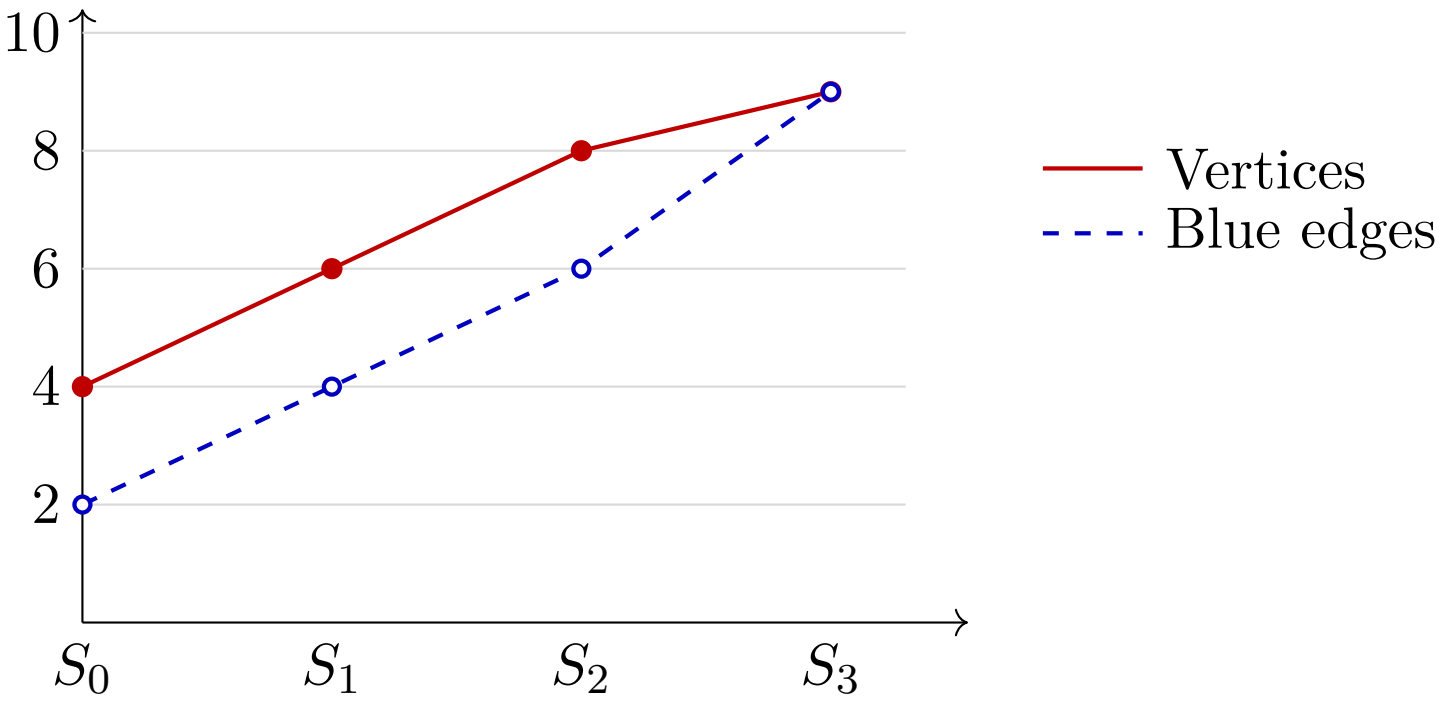
\begin{center}
\begin{tikzpicture}[x=1.65cm,y=.39cm,font=\small]
\draw[->] (0,0)--(3.55,0);
\draw[->] (0,0)--(0,10.4);
\foreach \y in {2,4,6,8,10}{
 \draw[gray!30] (0,\y)--(3.3,\y);
 \node[left] at (0,\y) {$\y$};
}
\foreach \x in {0,1,2,3}{\node[below] at (\x,0) {$S_{\x}$};}
\draw[red!75!black,thick] (0,4)--(1,6)--(2,8)--(3,9);
\draw[blue!75!black,thick,dashed] (0,2)--(1,4)--(2,6)--(3,9);
\foreach \x/\y in {0/4,1/6,2/8,3/9}{\fill[red!75!black] (\x,\y) circle[radius=2pt];}
\foreach \x/\y in {0/2,1/4,2/6,3/9}{\draw[blue!75!black,thick,fill=white] (\x,\y) circle[radius=1.5pt];}
\draw[red!75!black,thick] (3.85,7.7)--(4.25,7.7) node[right,black]{Vertices};
\draw[blue!75!black,thick,dashed] (3.85,6.6)--(4.25,6.6) node[right,black]{Blue edges};
\end{tikzpicture}
\par\smallskip
{\small Growth of the numbers of vertices and incompatibility edges.}
\end{center}

Of course, throughout the entire process,
\[
 J(S_0)=J(S_1)=J(S_2)=J(S_3)=P_*.
\]
Indeed, the join of the three initial partitions is already discrete. The total informational content is conserved, while the complexity of its organisation increases.

\subsection{Significance of the example}

This particular development illustrates almost every significant feature of the model:
\begin{itemize}
\item Temporal orientations generate spatial refinements.
\item New spatial refinements generate new temporal possibilities.
\item Non-atomic propagation introduces a second level of choice.
\item Previously established temporal orientations are preserved.
\item Expansion can continue after the discrete partition has appeared.
\item The process can stabilise without exhausting the complete refinement graph.
\end{itemize}
The incompatibilities and propagated joins at all four stages have been checked computationally using composition and intersection of the associated equivalence relations. This is one particular admissible development, not a claim that every choice from the initial state leads to the same terminal configuration.

The distinction between \emph{attaining the discrete partition} and \emph{completing the spatial state} is important. The former does not imply the latter. There is still structure to be generated, even when maximal distinguishability has been attained.

\section{Future developments} \label{sec8} 
There are two natural extensions of our model that we mention in this section, while leaving their further development to later work. 

\subsection{Towards a quantum formulation} 
Let $\mathfrak S(\Omega)$ denote the collection of all admissible spatial states within the complete refinement graph on $\Omega$. For each $S\in\mathfrak S(\Omega)$, let $\mathcal T(S)$ denote the set of acyclic orientations of its incompatibility graph.

Our space of admissible configurations is then
\[
\mathfrak C(\Omega)=
\{(S,\tau):S\in\mathfrak S(\Omega),\ \tau\in\mathcal T(S)\}.
\]

We can construct a Hilbert space with an orthonormal basis indexed by these configurations:
\[
\mathcal H_\Omega=
\bigoplus_{S\in\mathfrak S(\Omega)}\mathbb C^{\mathcal T(S)}.
\]
A basis vector can be written $|S,\tau\rangle$.

Thus a general quantum state has the form
\[
|\Psi\rangle=
\sum_{(S,\tau)\in\mathfrak C(\Omega)}c_{S,\tau}|S,\tau\rangle,
\qquad
\sum_{S,\tau}|c_{S,\tau}|^2=1.
\]

Already for a four-element universe, this is a substantial Hilbert space, its dimension given by
\[
\dim\mathcal H_\Omega=
\sum_{S\in\mathfrak S(\Omega)}|\mathcal T(S)|.
\]

Notice the appearance here of precisely the quantity we used to define our combinatorial entropy. Indeed, the subspace corresponding to a particular spatial state $S$ has dimension
\[
2^{\mathscr H(S)}.
\]
So our entropy already has a natural Hilbert-space interpretation as the logarithm to base two of the number of orthogonal temporal configurations supported by a spatial state.

There is a strong analogy with a quantum walk: 
In the usual discrete-time quantum walk on, say $\mathbb Z$, there is an additional internal degree of freedom, sometimes called the \emph{coin}, which determines the direction of propagation, see, for example \cite{Kempe}.

The Hilbert space is
\[
\mathcal H=\ell^2(\mathbb Z)\otimes\mathbb C^2,
\]
and the unitary evolution is typically a composition of a coin operator and a conditional shift operator.

There is a tempting analogy with our model:

\medskip

\begin{center}
\begin{tabular}{@{}p{.43\linewidth}p{.48\linewidth}@{}}
\toprule
Quantum walk & Refinement dynamics\\ \midrule
Position & Spatial state $S$\\
Internal coin state & Temporal state $\tau$\\
Coin operation & Choice of temporal orientation\\
Conditional shift & Propagation by refinement\\
Superposition of positions & Superposition of configurations\\
\bottomrule
\end{tabular}
\end{center}

\medskip

The particularly attractive feature is that our analogue of the coin is not something introduced artificially. The possible temporal states emerge from the incompatibility structure of the spatial state itself.
Moreover, unlike the usual quantum walk, the dimension of this internal space varies from one spatial state to another.

\subsection{The emergence of geometry} 
The spatial states considered in this paper are purely combinatorial objects, with no underlying metric or prescribed dimension. A further question is whether geometric structure can be recovered from such states. The geometric spectrum associated with a finite graph, developed in \cite{Ba1} provides a possible approach, consistent with the underlying philosophy of the present paper that geometry should emerge from combinatorial structure rather than be imposed upon it. 

\section*{Declaration on the use of generative AI}

During the development of this article, the author made
use of OpenAI's ChatGPT as an interactive
research tool. Its assistance included the exploration
and formulation of mathematical ideas, the development
and critical examination of definitions and arguments,
the construction and verification of examples, and the
generation of LaTeX and TikZ code for diagrams.
The author takes full
responsibility for its mathematical content and presentation.

\bibliographystyle{amsplain}
\bibliography{references}

@incollection{Ba1,
  author		= {Baird, P.},
  title			= {The geometric spectrum of a graph and associated curvatures},
  editor		= {Najman, L. and Romon, P.},
  booktitle		= {Modern Approaches to Discrete Curvature},
  pages			= {211--258},
  address		= {Cham, Switzerland},
  publisher		= {Springer},
  year			= {2017}
}

@article{BLS,
  author = {Bombelli, L. and Lee, J. and Meyer, D. and Sorkin, R.D.},
  title = {Spacetime as a causal set},
  journal = {Phys. Rev. Lett.},
  volume = {59},
  pages = {521--524},
  year = {1987}
}

@article{BvN,
  author = {Birkhoff, G. and von Neumann, J.},
  title = {The logic of quantum mechanics},
  journal = {Ann. Math.},
  volume = {37},
  number = {4},
  pages = {823--843},
  year = {1936}
}

@article{Gr,
author = {Griffiths, R.},
title = {Consistent histories and the interpretation of quantum mechanics},
journal = {Journal of Statistical Physics},
volume = {36},
pages = {219--272},
year = {1984}
}

@article{ZurekQD,
  author = {Zurek, Wojciech H.},
  title = {Quantum Darwinism},
  journal = {Nature Physics},
  volume = {5},
  pages = {181--188},
  year = {2009}
}

@article{Kempe,
  author = {Kempe, J.},
  title = {Quantum random walks: An introductory overview},
  journal = {Contemporary Physics},
  volume = {44},
  number = {4},
  pages = {307--327},
  year = {2003},
  doi = {10.1080/00107151031000110776}
}

@misc{Baird2026,
  author = {Baird, P.},
  title = {Endogenous Measures and Refinement Dynamics
           on Finite {$\sigma$}-Algebra Systems},
  year = {2026},
  note = {arXiv:2604.27655v1 [math.DS]},
  doi = {10.48550/arXiv.2604.27655}
}

\end{document}